\documentclass[12pt,reqno]{amsart}
\usepackage{amsmath}
\usepackage{amssymb}
\usepackage{amstext}
\usepackage{a4wide}
\usepackage{graphicx}
\usepackage{bm}
\usepackage{extarrows}
\usepackage{makecell}
\usepackage[all,pdf]{xy}
\usepackage{longtable}

\allowdisplaybreaks \numberwithin{equation}{section}
\usepackage{color}
\usepackage{cases}

\numberwithin{equation}{section}

\newtheorem{theorem}{Theorem}[section]
\newtheorem{lemma}{Lemma}[section]
\newtheorem{proposition}[lemma]{Proposition}
\newtheorem{corollary}[lemma]{Corollary}
\newtheorem*{conjecture}{Conjecture}

\theoremstyle{definition}

\newtheorem{definition}[lemma]{Definition}

\theoremstyle{remark}
\newtheorem{remark}[lemma]{Remark}

\DeclareSymbolFont{largesymbol}{OMX}{yhex}{m}{n}
\DeclareMathAccent{\Widehat}{\mathord}{largesymbol}{"62}

\newcommand{\C}{\mathbb{C}}
\newcommand{\Cs}{{\mathbb{C}^*}}
\newcommand{\Csn}{({\mathbb{C}^*})^n}
\newcommand{\Z}{\mathbb{Z}}
\newcommand{\N}{\mathbb{N}}

\newcommand{\SL}{\mathrm{SL}}
\newcommand{\GL}{\mathrm{GL}}
\newcommand{\Pnm}{\mathrm{P}(n,m)}
\newcommand{\Anm}{\mathrm{A}(n,m)}
\newcommand{\Aonenm}{\mathrm{A}_1(n,m)}
\newcommand{\Awnm}{\mathrm{A}_\omega(n,m)}
\newcommand{\Autcn}{\mathrm{Aut}(\mathbb{C}^{n})}
\newcommand{\Autonecn}{\mathrm{Aut}_1(\mathbb{C}^{n})}
\newcommand{\Autspctwon}{\mathrm{Aut}_{sp}(\mathbb{C}^{2n})}
\newcommand{\Autwcn}{\mathrm{Aut}_\omega(\mathbb{C}^{n})}
\newcommand{\Autpmwcn}{\mathrm{Aut}_{\pm\omega}(\mathbb{C}^{n})}
\newcommand{\Autcsn}{\mathrm{Aut}((\mathbb{C}^*)^{n})}
\newcommand{\Autwcsn}{\mathrm{Aut}_\omega((\mathbb{C}^*)^{n})}
\newcommand{\Autpmwcsn}{\mathrm{Aut}_{\pm \omega}((\mathbb{C}^*)^{n})}

\newcommand{\mo}{_{m,0}}

\newcommand{\Id}{\mathrm{Id}}
\newcommand{\D}{\mathrm{D}}
\newcommand{\Trm}{\mathrm{Tr}_m}
\begin{document}

\title{Subgroups generated by simple holomorphic automorphisms of $\Csn$}
\author{Zhangli Lin}
\email{linzhl@xmu.edu.cn}
\address{School of Mathematical Sciences, Xiamen University, Xiamen, Fujian, 361005, China}
\author{Xiangyu Zhou}
\email{xyzhou@math.ac.cn}
\address{Institute of Mathematics, AMSS, Chinese Academy of Sciences, Beijing, 100190, China}
%
\subjclass[2020]{32M17, 32M18, 32M25, 32M05, 32A10}
\keywords{automorphism group of $\C^{n}$, automorphism group of $(\Cs)^{n}$, holomorphic automorphism, density property, complex Lie group}

\begin{abstract}
Let $n \ge 2$ and let $\Autwcn$ denote the group of holomorphic automorphisms of $\mathbb{C}^n$ that preserve the form $\omega := (z_1 \cdots z_n)^{-1} dz_1 \wedge \dots \wedge dz_n$. In this paper, we prove that all simple holomorphic automorphisms we have found in $\Autwcn$ generate a subgroup which is meagre but dense under the compact open topology. A similar result also holds for the group $\Autwcn_E := \{ F \in \Autwcn : F|_E = \mathrm{Id} \}$, where $E := \{ z \in \mathbb{C}^n : z_1 \cdots z_n = 0 \}$ is the union of the coordinate hyperplanes of $\mathbb{C}^n$. This partially answers an open question posed by Rosay and Rudin in 1988. Finally we prove that all simple holomorphic automorphisms we have found in $\Autcsn$ generate a meagre subgroup.
\end{abstract}

\maketitle

\section{Introduction}\label{sectionintroduction}
\subsection{Background}
The group of holomorphic automorphisms of complex manifolds is a basic topic in several complex variables. For complex manifold $M$ we denote this group by $\mathrm{Aut}(M)$. It is a basic fact that under the compact open topology $\mathrm{Aut}(M)$ is a topological group and this topology can be induced by a complete metric, hence $\mathrm{Aut}(M)$ is a Baire space.

A well known result is that $\mathrm{Aut}(M)$ is a finite dimensional complex Lie group if $M$ is a compact complex manifold; another one is that $\mathrm{Aut}(M)$ is a finite dimensional real Lie group if $M$ is a bounded domain in $\C^n$, or more generally $M$ is a Kobayashi hyperbolic manifold (\cite[Section 3.1]{kobayashi1995bookgpMR0355886MR1336823}). In general this is not true for general complex manifolds, even for $M=\C^n$ where $n\ge 2$, the group $\Autcn$ is so big and complicated ($\mathrm{Aut}(\C)$ is just the affine automorphism group), it is an infinite dimensional group. 
A breakthrough on studying such groups was made by Anders\'en and Lempert in 1992 (\cite{andersen1992onthegroupMR1185588}), they showed that the simple holomorphic automorphisms of $\C^n$, called ``overshears", generate a dense but meagre subgroup of $\Autcn$. Similar results also hold for the volume-preserving subgroup $\Autonecn$ (\cite{andersen1990volumeMR1048723, andersen1992onthegroupMR1185588}) and symplectic subgroup $\Autspctwon$ (\cite{forstneric1996actionsMR1408866, lin2023variousMR4563862}).

From now on to the end of this paper we assume $n\ge 2$ is an integer unless otherwise stated. Three types of simple automorphisms have been found in $\Autcn$:
\begin{gather}
	z\mapsto \left(z_1,\dots,z_{j-1}, z_j+f,z_{j+1},\dots, z_n\right), \label{for1addtishear} \\
	z\mapsto \left(z_1,\dots,z_{j-1}, z_je^{f},z_{j+1},\dots, z_n\right), \label{for1multishear} \\
	z\mapsto \left(z_1e^{c_1g(z^\alpha)},\dots,z_ne^{c_ng(z^\alpha)}\right), \label{for1simpleaut}
\end{gather}
where $1\le j\le n$, $z:=(z_1,\dots, z_n)\in \C^n$, $c:=(c_1,\dots, c_n)\in \C^n$, $\alpha:=(\alpha_1,\dots, \alpha_n)\in \N^n$ ($0\in \N$!) such that $c\cdot \alpha:=\sum c_j\alpha_j=0$, $z^\alpha:=z_1^{\alpha_1}\dots z_n^{\alpha_n}$, $f\in \mathcal{O}(\C^n)$ is independent of $z_j$, and $g\in \mathcal{O}(\C)$. They are actually automorphisms and their inverses have the same forms with $-f, \ -g$ in place of $f, \ g$. An automorphism having form (\ref{for1addtishear}) ((\ref{for1multishear})) is called an additive (multiplicative) shear. We shall point out that all the linear additive shears generate the group $\SL(n,\C)$, and all the linear additive and linear multiplicative shears generate the group $\GL(n,\C)$, even if we require $f$ in (\ref{for1addtishear}) and (\ref{for1multishear}) only depends on one variable (\cite[Theorem A]{andersen1990volumeMR1048723}).

In a pioneer paper of Rosay and Rudin in 1988 (\cite{rosay1988holomorphicMR929658}), they used the additive shears to investigate the holomorphic self-maps and automorphisms of $\C^n$, some new phenomena were discovered and several open questions were posed. One of these questions is \textit{whether the additive shears generate a dense subgroup of $\Autonecn$?} In 1990, Anders\'en published an outstanding paper and gave an affirmative answer to this question (\cite{andersen1990volumeMR1048723}). Two years later Anders\'en and Lempert made a breakthrough on the group $\Autcn$ (\cite{andersen1992onthegroupMR1185588}), they prove that the additive and multiplicative shears generate a dense but meagre subgroup of $\Autcn$. Their proof was rephrased by Forstneri\v{c} and Rosay in 1993 (\cite{forstneric1993approximationMR1213106}) with some crucial new ideas which were improved by Varolin in 2001 (\cite{varolin2001thedensityMR1829353}). There are some new progress about this direction in complex analysis and geometry since their works, and the core idea and method is called Anders\'en-Lempert theory. For more details on this direction, the reader is referred to a recent nice survey of Forstneri\v{c} and Kutzschebauch (\cite{forstneric2022thefirstMR4440754}).

More general than (\ref{for1multishear}) and (\ref{for1simpleaut}) we consider the following automorphism:
\begin{align}\label{for1generalaut}
	z\mapsto \left(z_1e^{c_1\sum_{\alpha\in \N^n}a_\alpha z^\alpha},\dots,z_ne^{c_n\sum_{\alpha\in \N^n}a_\alpha z^\alpha} \right)
\end{align}
where $c:=(c_1, \dots, c_n)\in \C^n$ and $\sum a_\alpha z^\alpha\in \mathcal{O}(\C^n)$ such that $a_\alpha =0$ if $c\cdot \alpha:=\sum c_j\alpha_j\neq 0$, this means the series only has term $z^\alpha$'s such that $c\cdot \alpha=0$. (\ref{for1generalaut}) is actually an automorphism: if we denote map by $z\mapsto w:=(w_1,\dots, w_n)$, then $w^\alpha=z^\alpha$ if $a_\alpha \neq 0$ and hence $z_j=w_je^{-c_j\sum a_\alpha z^\alpha}=w_je^{-c_j\sum a_\alpha w^\alpha}$ for all $j$, this also shows that the inverse of (\ref{for1generalaut}) has the same form with $-c$ in place of $c$.

The automorphisms (\ref{for1multishear}) and (\ref{for1simpleaut}) are both special cases of (\ref{for1generalaut}). In this viewpoint we have only two types of simple holomorphic automorphisms: (\ref{for1addtishear}) and (\ref{for1generalaut}). We shall point out that (\ref{for1addtishear}) preserves the invariant volume form of the complex Lie group $\C^n$: $$\Omega:=dz_1\wedge \dots \wedge dz_n,$$
this is equivalent to say the Jacobian determinant of (\ref{for1addtishear}) is identically 1. Similarly (\ref{for1generalaut}) preserves the invariant volume form of the complex Lie group $(\C^*)^n$ (Note that (\ref{for1generalaut}) is in $\Autcsn$, $\C^*:=\C-\{0\}$.):
\begin{align*}
	\omega:=\frac{dz_1\wedge \dots \wedge dz_n}{z_1\dots z_n},
\end{align*}
this is equivalent to saying
\begin{align}\label{for1preserveomega}
	F^*\omega=\omega, \ \text{or equivalently,}\ z_1\dots z_n\det \D F= f_1\dots f_n
\end{align}
if we denote (\ref{for1generalaut}) by $F:=(f_1,\dots ,f_n)$.

\begin{remark}
	When $n=2$ there is an automorphism of type (\ref{for1generalaut}) which is not a finite composition of the automorphisms of type (\ref{for1multishear}) (\cite[Theorem 8.1]{andersen1992onthegroupMR1185588}), and (\ref{for1simpleaut}) coincides with (\ref{for1generalaut}). When $n>2$ there is an automorphism of type (\ref{for1generalaut}) which is not a finite composition of the automorphisms of type (\ref{for1simpleaut}), for a proof please refer to the method of the proof in \cite[Theorem 1.1 (2)]{lin2023variousMR4563862}. But we do not know whether there is an automorphism of type (\ref{for1generalaut}) which is not a finite composition of the automorphisms of types (\ref{for1multishear}) and (\ref{for1simpleaut}) if $n>2$.
\end{remark}

Anders\'en and Lempert established the following beautiful results:
\begin{itemize}
	\item
	The automorphisms of types (\ref{for1addtishear}) and (\ref{for1generalaut}) generate a meagre but dense subgroup of $\Autcn$. In fact, ``meagre" also holds even if we count in other countably many concrete holomorphic automorphisms, and the ``most simple" automorphisms of types (\ref{for1addtishear}) and (\ref{for1multishear}) are sufficient to generate a dense subgroup of $\Autcn$.
	\item
	The automorphisms of type (\ref{for1addtishear}) generate a meagre but dense subgroup of $\Autonecn$. In fact, ``meagre" also holds even if we count in other countably many concrete volume-preserving holomorphic automorphisms, and the ``most simple" automorphisms of type (\ref{for1addtishear}) are sufficient to generate a dense subgroup of $\Autonecn$.
\end{itemize}
The word ``most simple" means the function $f$ in (\ref{for1addtishear}) and (\ref{for1multishear}) only depends on one variable. The above results are slightly stronger than the original version of Anders\'en and Lempert's, for a comprehensive proof see \cite{andersen1990volumeMR1048723, andersen1992onthegroupMR1185588, forstneric1993approximationMR1213106, lin2023variousMR4563862}.

\subsection{Main results}
In this paper we investigate the subgroup generated by the automorphisms of type (\ref{for1generalaut}). Note that (\ref{for1preserveomega}) holds, so we firstly consider the group
\begin{align*}
	\Autwcn:=\{F\in \Autcn: F^*\omega=\omega\}.
\end{align*}
This is a closed subgroup of $\Autcn$ and hence a Baire space. Also it can be viewed as a subgroup of $\Autcsn$, this is because $F(E)\subset E$ follows from (\ref{for1preserveomega}) where
\begin{align*}
	E:=\{z\in \C^n: z_1\dots z_n=0\},
\end{align*}
similarly $F^{-1}(E)\subset E$ and hence $F(E)=E$, thus $F|_{\Csn}\in \Autcsn$ since $(\C^*)^n=\C^n-E$. And $F(0)=0$ holds since 0 is the only point in $E$ which belongs to $n$ distinct analytic hypersurfaces in $E$. Another type of simple automorphism in $\Autwcn$ is the even permutation map:
\begin{align}\label{for1evenpermutation}
	T_\sigma: z\mapsto (z_{\sigma(1)},\dots, z_{\sigma(n)}),
\end{align}
where $\sigma$ is an even permutation of $\{1,\dots, n\}$. Obviously $T_\sigma\circ T_\tau=T_{\tau\sigma}$ and $T_\sigma^{-1}=T_{\sigma^{-1}}$.

Our first main theorem is as follows.
\begin{theorem}\label{mainthm1}
	The automorphisms of types (\ref{for1generalaut}) and (\ref{for1evenpermutation}) generate a meagre but dense subgroup of $\Autwcn$. Moreover, for any $F\in \Autwcn$, there exists a unique even permutation map $T_\sigma$ such that $T_\sigma \circ F$ can be compactly approximated by finite compositions of the automorphisms of type (\ref{for1generalaut}) of the following forms:
	\begin{gather*}
		z\mapsto \bigl( z_1, \dots, z_{k-1}, z_ke^{az^\alpha}, z_{k+1}, \dots , z_n \bigr),
	\end{gather*}
	where $1\le k\le n, \ a\in \C, \ \alpha\in \N^n$ satisfies $\alpha_k=0$; and
	\begin{gather*}
		z\mapsto \bigl(z_1, \dots, z_{k-1}, z_ke^{a\alpha_l z^\alpha}, z_{k+1}, \dots , z_{l-1}, z_le^{-a\alpha_k z^\alpha}, z_{l+1},\dots,  z_n\bigr),
	\end{gather*}
	where $1\le k<l\le n, \ a\in \C, \ \alpha\in \N^n$ satisfies $\alpha_k, \alpha_l>0$.
\end{theorem}

\begin{remark}\label{rmk1twocases}
	If we incorporate the odd permutation map in (\ref{for1evenpermutation}), then Theorem \ref{mainthm1} also holds when $\Autwcn$ is replaced by $$\Autpmwcn:=\{F\in \Autcn: F^*\omega=\pm \omega\},$$ provided that the word ``even" is omitted. If we restrict attention to the automorphisms of type (\ref{for1generalaut}), then Theorem \ref{mainthm1} remains valid after replacing $\Autwcn$ by the group $$\{F=(f_1\,\dots, f_n)\in \Autcn: F^*\omega=\omega, \ z_j|f_j\ \text{for all }j\},$$ 
	removing the phrases ``and (\ref{for1evenpermutation})" and setting $T_\sigma =\Id$.
\end{remark}

\

Next we consider the subgroup of $\Autwcn$ consisting of the automorphisms fixing every point of $E=\{z\in \C^n: z_1\dots z_n=0\}$. We denote this group by
\begin{align*}
	\Autwcn_E:=\left\{F\in \Autcn: F^*\omega=\omega, \ F|_E=\Id\right\}.
\end{align*}
The automorphism (\ref{for1generalaut}) is in this group if and only if the following condition holds:
\begin{gather}\label{for1conditfixE}
	z_1\dots z_n|c_jz_j\sum a_\alpha z^\alpha, \ j=1,\dots, n.
\end{gather}
When $n=2$ and $c\neq 0$ this is the case if and only if $a_0=0$. The automorphism (\ref{for1evenpermutation}) is in $\Autwcn_E$ if and only if it is the identity map.

In 1988, Rosay and Rudin posed the following question (dimension 2 there for simplicity):

\newtheorem*{question}{Question}
\begin{question}{\cite[first part of open question 9]{rosay1988holomorphicMR929658}}
	whether the automorphisms of type (\ref{for1simpleaut}) that fix every point of $E$ generate the group $$\Autcn_E:=\{F\in \Autcn: F\ \text{fixes every point of}\ E\}?$$
\end{question}

Note that the automorphisms of type (\ref{for1simpleaut}) that fix every point of $E$ are automorphisms of type (\ref{for1generalaut}) with condition (\ref{for1conditfixE}), and $\Autwcn_E$ is a Baire space since it is a closed subgroup of $\Autcn$, therefore our second main theorem as below gives a negative answer to this question.

\begin{theorem}\label{mainthm2}
	The automorphisms of type (\ref{for1generalaut}) with condition (\ref{for1conditfixE}) generate a meagre but dense subgroup of $\Autwcn_E$. Moreover, any $F\in \Autwcn_E$ can be compactly approximated by finite compositions of the automorphisms of the forms
	\begin{gather*}
		z\mapsto \left(z_1, \dots, z_{k-1}, z_ke^{az^\alpha}, z_{k+1}, \dots , z_n \right),
	\end{gather*}
	where $1\le k\le n, \ a\in \C, \ \alpha\in \N^n$ such that $\alpha_1,\dots, \hat{\alpha_k}, \dots, \alpha_n>0, \ \alpha_k=0$ and
	\begin{gather*}
		z\mapsto \left(z_1, \dots, z_{k-1}, z_ke^{a\alpha_n z^\alpha}, z_{k+1}, \dots , z_{n-1},  z_ne^{-a\alpha_k z^\alpha}\right),
	\end{gather*}
	where $1\le k\le n-1, \ a\in \C$ and $\alpha\in (\N^+)^n$.
\end{theorem}

Although we have answered the question in the negative, this provides no structural insight into the group $\Autcn_E$ that pertains to Rosay and Rudin's inquiry. The group $\Autwcn_E$ in our theorem is a subgroup of $\Autcn_E$. If it were the case that $\Autwcn_E = \Autcn_E$, then our theorem would completely resolve the question they posed. Unfortunately, whether $\Autwcn_E = \Autcn_E$ holds remains unknown; in fact, this is related to a long-standing open problem. We will provide further details at the end of the introduction.

\

Finally we consider the group
\begin{align*}
	\Autwcsn:=\{F\in \Autcsn: F^*\omega=\omega\}.
\end{align*}
A simple automorphism in this group like (\ref{for1generalaut}) is
\begin{align}\label{for1generalaut2}
	z\mapsto \left(z_1e^{c_1\sum_{\alpha\in \Z^n}a_\alpha z^\alpha},\dots,z_ne^{c_n\sum_{\alpha\in \Z^n}a_\alpha z^\alpha} \right)
\end{align}
where $\sum a_\alpha z^\alpha\in \mathcal{O}((\C^*)^n)$ such that $a_\alpha =0$ if $c\cdot \alpha\neq 0$. This is actually an automorphism of $(\C^*)^n$ and its inverse has the same form with $-c$ in place of $c$. Another type of simple automorphism in $\Autwcsn$ is the following rational automorphism
\begin{align}\label{for1rationalaut}
	R_A: z\mapsto (z_1^{a_{11}}\dots z_n^{a_{1n}}, \dots, z_1^{a_{n1}}\dots z_n^{a_{nn}}),
\end{align}
where $A:=(a_{ij})_{n\times n}\in \SL(n,\Z)$. If $A\in \pm\SL(n,\Z)$ then $$R_A\in \Autpmwcsn:=\{F\in \Autcsn: F^*\omega=\pm \omega\}.$$ It can be verified that $R_A^{-1}=R_{A^{-1}}$.

Our last main theorem is as follows.
\begin{theorem}\label{mainthm3}
	The automorphisms of types (\ref{for1generalaut2}) and (\ref{for1rationalaut}) generate a meagre subgroup of $\Autwcsn$.
\end{theorem}

\begin{remark}
	Similarly to Remark \ref{rmk1twocases}, if we incorporate the rational automorphisms $R_A$ with $\det A=-1$, then Theorem \ref{mainthm3} also holds when $\Autwcsn$ is replaced by $$\Autpmwcsn:=\{F\in \Autcsn: F^*\omega=\pm \omega\}.$$ Anders\'{e}n believed that (\cite[page 1079]{andersen2000completeMR1641696}) \emph{if n=2 then the automorphisms of types (\ref{for1generalaut2}) and (\ref{for1rationalaut}) with $A\in \pm \SL(2,\Z)$ generate \emph{Aut}$((\Cs)^2)$.} (We point out that in that paper the condition $a_{11}a_{22}-a_{12}a_{21}=1$ should be corrected to $a_{11}a_{22}-a_{12}a_{21}=\pm 1$.) We have now shown that this is not the case in general. 
\end{remark}

\begin{remark}
	The property ``meagre" in the main theorems is not always true for infinite dimensional subgroup of $\Autcn$. For example when $n=2$ the group $$\{F\in \mathrm{Aut}(\C^2): \det \D F=1, \ F|_E=\Id\}$$ is precisely consisting of the automorphisms of the form $$z\mapsto (z_1e^{f(z_1z_2)},z_2e^{-f(z_1z_2)})$$ where $f\in \mathcal{O}(\C)$ such that $f(0)=0$ (\cite{peschl1956automorphismesMR0078455, nishimura1986applicationsMR0864471}).
\end{remark}

\begin{remark}
	In contrast to the first two main theorems, we do not prove the density of the subgroup in Theorem \ref{mainthm3}. This would be possible if we could show that for every $G \in \Autwcsn$ of the form $G(z) = (z_1 e^{g_1(z)}, \dots, z_n e^{g_n(z)})$, there exists a $C^2$ map $G: [0,1] \times \Csn \to \Csn$ such that $G(0, \cdot) = \mathrm{Id}$, $G(1, \cdot) = G$, and $G(t, \cdot) \in \Autwcsn$ for all $t \in [0,1]$.
\end{remark}

\ 

\subsection{Remarks on the main theorems}
There is a long-standing open problem in several complex variables, stated as follows: 
\begin{conjecture}
	For any $F\in \Autcsn$, it holds that $F^*\omega=\pm \omega$. 
\end{conjecture}
If the conjecture is true, then it immediately follows that
\begin{gather*}
	\Autpmwcn=\{F\in \Autcn: F(E)=E\}, \\
	\Autwcn_E=\Autcn_E, \ \ \ \Autpmwcsn=\Autcsn, 
\end{gather*}
and consequently the statements of our three main theorems would become more delicate: 
\begin{itemize}
	\item Theorem \ref{mainthm1} would become a theorem on the subgroup of automorphisms of $\mathbb{C}^n$ that leave the union of the coordinate hyperplanes invariant;
	\item Theorem \ref{mainthm2} would become a theorem on the subgroup of automorphisms of $\mathbb{C}^n$ that fix every point of the union of coordinate hyperplanes;
	\item Theorem \ref{mainthm3} would become a theorem on the subgroup of automorphisms of $(\mathbb{C}^*)^n$.
\end{itemize}

\

This paper is organized as follows. In section \ref{sectionsome} we provide some auxiliary lemmas that will be used in later sections. In section \ref{sectionthelie} we investigate some Lie groups and Lie algebras related to the groups of the main theorems, this section is serving for the proofs the main theorems. In section \ref{sectionproofs} we will develop the techniques in \cite{andersen1990volumeMR1048723, andersen1992onthegroupMR1185588, forstneric1993approximationMR1213106, lin2023variousMR4563862} to prove the main theorems.

For convenience we list the symbols that will be used throughout this paper.

	\begin{longtable}{l|l}
		\caption{symbol list}\\
		\hline
		$n,m$ & $n\ge 2,\ m\ge 1$ are integers unless otherwise stated \\
		$z$   &   $z:=(z_1,\dots,z_n)$ unless otherwise stated \\
		$\mathrm{e}_1,\dots,\mathrm{e}_n$   &  the standard basis of $\C^n$\\
		$z^\alpha$     &   $z_1^{\alpha_1}\dots z_n^{\alpha_n}$    \\
		$z\cdot w$     &   $z_1w_1+\dots+z_nw_n$    \\
		$\Vert \alpha\Vert_1$     &   the 1-norm of $\alpha$, i.e. $\Vert \alpha\Vert_1=\sum_{j=1}^{n}\vert \alpha_j \vert$ if $\alpha=(\alpha_1,\dots,\alpha_n)$    \\
		
		$\Id$     &   the identity map    \\
		$F_{m,a}$     &   the Taylor polynomial $\sum_{\substack{\alpha\in \N^n-\{0\} \\ \Vert\alpha\Vert_1\le m}}\frac{1}{\alpha!}\frac{\partial^\alpha F}{\partial z^\alpha}(a)z^\alpha$   \\
		$\Trm(F)$     &    $F_{m,0}$   \\
		$\mathrm{div}F$     &   $\sum_{j=1}^{n}\frac{\partial f_j}{\partial z_j}$ where $(f_1,\dots,f_n):=F$    \\
		$\omega$     &   $\frac{dz_1\wedge \dots \wedge dz_n}{z_1\dots z_n}$    \\
		
		$\N$    &   $\{0,1,2,3,\dots\}$    \\
		$\Cs$    &    $\C-\{0\}$   \\
		$E$     &    the union of the coordinate hyperplanes $E:=\{z\in \C^n: z_1\dots z_n=0\}$   \\
		$\#A$     &   the number of the elements in the set $A$    \\
		
		$\C[[z]]$     &     the ring of formal power series in $z:=(z_1,\dots, z_n)$ with $\C$-coefficients  \\
		$\C[[z]]_0^n$     &   $\{F=(f_1,\dots, f_n): \text{each}\ f_j\in \C[[z]] \ \text{and}\ f_j(0)=0\}$    \\
		
		$\Pnm$     &   $\{P=(p_1,\dots,p_n): p_j\in \C[z_1,\dots,z_n] ,\ \deg p_j\le m, \ p_j(0)=0 \ \text{for all}\ j\}$ \\
		$\Anm$     &    $\{P\in \Pnm: \det \D P(0)\neq 0\}$      \\
		$\Aonenm$     &    $\{P\in \Anm: \det \D P=1+O(|z|^m)\ \text{as}\ z\to 0\}$      \\
		$\Awnm_I$     &     $\{P\in \Anm: P\ \text{satisfying}\ (\ref{for3preservew})\ \text{and}\  (\ref{for3leftEinvariant})\}$     \\
		$\Awnm_E$     &    $\{P\in \Anm: P\ \text{satisfying}\ (\ref{for3preservew})\ \text{and}\  (\ref{for3fixE})\}$   \\
		
		$\mathrm{Aut}(M)$ & the group of the holomorphic automorphisms of $M$ \\
		$\Autwcn$     &    $\{F\in \Autcn: F^*\omega=\omega\}$     \\
		$\Autcn_E$     &    $\{F\in \Autcn:  F|_E=\Id\}$     \\
		$\Autwcn_E$     &    $\{F\in \Autcn:  F^*\omega=\omega, \ F|_E=\Id\}$     \\
		$\Autwcsn$     &    $\{F\in \Autcsn: F^*\omega=\omega\}$     \\
		$\Autwcn_I$     &    $\{F\in \Autcn: F^*\omega=\omega, \ \D F(0)=I_n\}$     \\
		$\Autpmwcn$     &    $\{F\in \Autcn: F^*\omega=\pm\omega\}$     \\
		$\Autonecn$     &    $\{F\in \Autcn: \det \D F=1\}$     \\
		$\Autonecn_{0,\Z^n}$     &    $\{F\in \Autonecn: F(0)=0, \ F(z+\Z^n)=F(z)+\Z^n\ \text{for each}\ z\}$
	\end{longtable}

\section{Some auxiliary lemmas}\label{sectionsome}
In this section we give several lemmas that will be used in later sections. The first is the formal inverse function theorem and its corollaries. Recall that $\C[[z]]$ is the ring consisting of formal power series in $z:=(z_1,\dots, z_n)$ with complex coefficients. Define
\begin{align*}
	\C[[z]]_0^n:=\{F=(f_1,\dots, f_n): \text{each}\ f_j\in \C[[z]] \ \text{and}\ f_j(0)=0\},
\end{align*}
$f_j(0)=0$ means $f_j$ has zero constant term. Obviously $\C[[z]]_0^n$ is a monoid with unity $z=(z_1,\dots, z_n)$ under the composition operation $(F,G)\mapsto F\circ G$, and $\mathcal{O}(\C^n, \C^n)_0$ -- the monoid consists of holomorphic maps from $\C^n$ to $\C^n$ fixing 0 -- is a submonoid of $\C[[z]]_0^n$. The following formal inverse function theorem provides a method to calculate the inverse of $F\in \C[[z]]_0^n$.
\begin{theorem}\label{thm2formalinverse}
	$F\in \C[[z]]_0^n$ has a left (right) inverse $G$ if and only if $\det \D F(0)\neq 0$, i.e. $F_1$ is a non-degenerate linear map where $F=F_1+F_2+\dots$ is the homogeneous representation. In this case $G$ is also a right (left) inverse of $F$. Moreover we can successively calculate the $m$-homogeneous part $G_m$ of $G=G_1+G_2+\dots$ by $G_1=F_1^{-1}$ and
	\begin{align*}
		G_{m+1}= \text{the}\ (m+1)\text{-homogeneous part of}\ -(G_1+\dots +G_m)\circ F\circ F_1^{-1}
	\end{align*}
	for any $m\ge 1$.
\end{theorem}
\begin{proof}
	See \cite[Theorem 1.1.2 and Lemma 1.1.3]{essen2000bookMR1790619}.
\end{proof}

\begin{corollary}\label{coro2coefficient}
	Let $F,F_1,\dots,F_k\in \C[[z]]_0^n$ and $\det \D F(0)\neq 0$. If $m\in \N^+$, then the coefficients of $m$-homogeneous terms of $F_1\circ \dots \circ F_k$ are polynomials (with $\N$-coefficients) of the coefficients of degree $\le m$ terms of $F_1,\dots,F_k$, the coefficients of $m$-homogeneous terms of $F^{-1}$ are rational functions of the coefficients of degree $\le m$ terms of $F$, if moreover we fix the linear part of $F$ as $z$ then these rational functions are all polynomials (with $\Z$-coefficients) .
\end{corollary}
\begin{proof}
	For $F_1\circ \dots \circ F_k$, when $k=1,2$ it is obvious, when $k>2$ use the induction. For $F^{-1}$, by the induction and the inverse formula in Theorem \ref{thm2formalinverse}.
\end{proof}

We use the symbol $O(|z|^m)$ to denote those $f$'s in $\C[[z]]$ or $F$'s in $\C[[z]]_0^n$ which only have degree $\ge m$ terms, this coincides with ``$f,F=O(|z|^m)$ as $z\to 0$" in the sense of functional theory when $f,F$ are holomorphic near 0. The following corollary will be used in the proof of Proposition \ref{prop3liegroupdim}.
\begin{corollary}\label{coro2inverse}
	Let $F=(f_1,\dots, f_n)\in \C[[z]]_0^n$ such that $\det \D F(0)\neq 0$ and $f_j=z_j+z_jO(|z|)$ for all $j$, then also $g_j=z_j+z_jO(|z|)$ where $G=(g_1,\dots, g_n):=F^{-1}$. If moreover $f_j=z_j+z_1\dots z_nO(1)$ for all $j$, then also $g_j=z_j+z_1\dots z_nO(1)$ for all $j$.
\end{corollary}
\begin{proof}
	Use the induction on $m$ to prove $z_j|(G_m)_j$, where $$G_m:=\left((G_m)_1,\dots,(G_m)_n\right)$$ is the $m$-homogeneous part of $G$, by the inverse formula in Theorem \ref{thm2formalinverse} this is obvious. The proof of the last case is similar.
\end{proof}

\

Next is a theorem on the subgroup of free abelian group and its corollary.

\begin{theorem}\label{thm2freeabelian}
	Let $F$ be a free abelian group of rank $=n$ and $G\le F$ is a nonzero subgroup. Then there exists a basis $\{x_1,\dots, x_n\}$ of $F$, a positive integer $r\le n$ and positive integers $d_1,\dots, d_r$ with $d_j|d_{j+1}$ for all $j$ such that $G$ is free abelian with basis $\{d_1x_1,\dots, d_rx_r\}$.
\end{theorem}
\begin{proof}
	See \cite[Chapter 2, Theorem 1.6]{hungerford1974}.
\end{proof}

Applying this theorem to $\Z^n$, we have the following corollary which will be used in the ``meagre" parts of the proofs of the main theorems. We denote by $\#A$ the number of the elements in the set $A$.
\begin{corollary}\label{coro2freesubgroup}
	Let $c\in \C^n-\{0\}$ and $G$ be a subgroup of $\Z^n$ such that $c\cdot \alpha=0$ for any $\alpha\in G$. If $m\in \N$, then
	\begin{align*}
		\#\{z^\alpha: \alpha \in G\cap \N^n: \Vert \alpha\Vert_1\le m\}\le \left( \begin{array}{c}
			m+n-1 \\
			n-1
		\end{array}\right).
	\end{align*}
\end{corollary}
\begin{proof}
	If $G=\{0\}$ the proof is obvious, now we assume $G\neq\{0\}$. By the above theorem there exists a basis $\{x_1,\dots, x_n\}$ of $\Z^n$, a positive integer $r\le n$ and positive integers $d_1,\dots, d_r$ with $d_j|d_{j+1}$ for all $j$ such that $G$ is free abelian with basis $\{d_1x_1,\dots, d_rx_r\}$. By the condition of $c$ we have $r\le n-1$. The map
	\begin{align*}
		f: \Z^r&\to G, \\
		\beta:=(\beta_1,\dots,\beta_r)&\mapsto \beta_1d_1x_1+\dots+\beta_rd_rx_r
	\end{align*}
	is a group isomorphism. Assume $d_jx_j=(y_{j1},\dots,y_{jn})$ for $j=1,\dots,r$, then the matrix
	\begin{align*}
		\begin{pmatrix}
			y_{11} & \dots & y_{1n} \\
			\vdots &       & \vdots  \\
			y_{r1} & \dots & y_{rn}
		\end{pmatrix}
	\end{align*}
	has rank $=r$ and hence it has a full rank submatrix
	\begin{align*}
		\begin{pmatrix}
			y_{1k_1} & \dots & y_{1k_r} \\
			\vdots   &       & \vdots  \\
			y_{rk_1} & \dots & y_{rk_r}
		\end{pmatrix},
	\end{align*}
	thus the map
	\begin{align*}
		g: \Z^r&\to \Z^r, \\
		\beta:=(\beta_1,\dots,\beta_r)&\mapsto\left(\sum_{j=1}^{r}\beta_jy_{jk_1},\dots,\sum_{j=1}^{r}\beta_jy_{jk_r}\right)
	\end{align*}
	is injective. Therefore
	\begin{align*}
		&\#\{z^\alpha: \alpha \in G\cap \N^n: \Vert \alpha\Vert_1\le m\}\\
		=&\#\{\alpha \in G: \alpha_1\ge 0,\ \dots,\ \alpha_n\ge 0, \ \Vert \alpha\Vert_1\le m\}\\
		=&\#f^{-1}\left(\{\alpha \in G: \alpha_1\ge 0,\ \dots,\ \alpha_n\ge 0, \ \Vert \alpha\Vert_1\le m\}\right)\\
		=&\#\{\beta \in \Z^r: \sum_{j=1}^{r}\beta_jy_{j1}\ge 0,\ \dots,\ \sum_{j=1}^{r}\beta_jy_{jn}\ge 0, \ \sum_{k=1}^{n}\sum_{j=1}^{r}\beta_jy_{jk}\le m\}\\
		\le&\#\{\beta \in \Z^r: \sum_{j=1}^{r}\beta_jy_{jk_1}\ge 0,\ \dots,\ \sum_{j=1}^{r}\beta_jy_{jk_r}\ge 0, \ \sum_{i=1}^{r}\sum_{j=1}^{r}\beta_jy_{jk_i}\le m\}\\
		=&\#g^{-1}\left(\{\gamma \in \Z^r: \gamma_1\ge 0,\ \dots,\ \gamma_r\ge 0, \ \Vert \gamma\Vert_1\le m\}\right)\\
		\le&\#\left(\{\gamma \in \Z^r: \gamma_1\ge 0,\ \dots,\ \gamma_r\ge 0, \ \Vert \gamma\Vert_1\le m\}\right)\\
		=&\sum_{j=0}^{m}\#\{\gamma \in \N^r: \Vert \gamma\Vert_1=j\}=\sum_{j=0}^{m}\left(
		\begin{array}{c}
			r+j-1 \\
			r-1
		\end{array}\right)\\
		=&\sum_{j=0}^{m}\left[\left(
		\begin{array}{c}
			r+j \\
			r
		\end{array}\right)-\left( \begin{array}{c}
			r+j-1 \\
			r
		\end{array}\right)\right]=
		\left(
		\begin{array}{c}
			m+r \\
			r
		\end{array}\right)\le \left(
		\begin{array}{c}
			m+n-1 \\
			n-1
		\end{array}\right).
	\end{align*}
\end{proof}

\

Finally we give some basic lemmas from dynamical system and topology without proofs. Denote $\varphi_{t_1,t_0}^{X}$ as the flow of the time-dependent vector field $X_t$, and $\varphi_{t}^{Y}$ as the flow of the time-independent vector field $Y$. The following four lemmas will be used in the ``dense" parts of the proofs of the first two main theorems, they have obvious geometric significance.

\begin{lemma}\label{lem2vectorfieldpiece}
	Let $M$ be a $C^1$ manifold and $X_t \ (t\in[0,1])$ be a time-dependent $C^1$ vector field on $M$ with flow $\varphi_{t_1,t_0}^{X}$. Then
	\begin{align*}
		\left\{\Gamma_k:=\varphi_\frac{1}{k}^{X_\frac{k-1}{k}}\circ \dots \varphi_\frac{1}{k}^{X_\frac{1}{k}}\circ \varphi_\frac{1}{k}^{X_0}\right\}_{k\ge 1}	
	\end{align*}
	compactly converges to $\varphi_{1,0}^{X}$. This means for every compact set $K$ in the domain of $\varphi_{1,0}^{X}$, when $k$ is large enough (assume $k>N$), $\Gamma_k$ is defined on $K$ and $\{\Gamma_k\}_{k>N}$ uniformly converges to $\varphi_{1,0}^{X}$ on $K$.
\end{lemma}
Lemma \ref{lem2vectorfieldpiece} means we can compactly approximate the flow of a time dependent vector field by the flow of the associated piecewise time independent vector field, for a proof see \cite[Theorem 4.1]{andersen1990volumeMR1048723} and \cite[Lemma 4.1]{andersen1992onthegroupMR1185588}.

\begin{lemma}\label{lem2vectorfieldapprox}
	Let $\{X_k\}_{k\ge 1}$ be a sequence of $C^1$ vector fields on a $C^1$ manifold $M$. If $\{X_k\}_{k\ge 1}$ compactly converges to a $C^1$ vector field $X$ on $M$ by the $C^1$-norm, then $\{\varphi_t^{X_k}\}_{k\ge 1}$ compactly converges to $\varphi_t^X$ for each $t$. This means for every compact set $K$ in the domain of $\varphi_t^X$, when $k$ is large enough (assume $k>N$), $\varphi_t^{X_k}$ is defined on $K$ and $\{\varphi_t^{X_k}\}_{k>N}$ uniformly converges to $\varphi_t^X$ on $K$.
\end{lemma}

Lemma \ref{lem2vectorfieldapprox} shows that the approximation of the vector fields follows the approximation of the flows, it is a simple corollary of the continuous dependence on the parameter of solution of system of ordinary differential equations.

\begin{lemma}\label{lem2vectorfieldsum}
	Let $X_1,\dots,X_m$ be $C^1$ vector fields on a $C^1$ manifold $M$. If $X=X_1+\dots+X_m$, then
	\begin{align*}
		\left\{\Gamma_{k,t}:=\left(\varphi_\frac{t}{k}^{X_m}\circ \dots \circ \varphi_\frac{t}{k}^{X_1}\right)^k\right\}_{k\ge 1}	
	\end{align*}
	compactly converges to $\varphi_{t}^{X}$ for each $t$. This means for every compact set $K$ in the domain of $\varphi_{t}^{X}$, when $k$ is large enough (assume $k>N$), $\Gamma_{k,t}$ is defined on $K$ and $\{\Gamma_{k,t}\}_{k>N}$ uniformly converges to $\varphi_{t}^{X}$ on $K$.
\end{lemma}

There is a more general result for Lemma \ref{lem2vectorfieldsum}, see \cite[Section 4.8]{forstneric2017bookMR3700709}. For a proof of the following lemma, see \cite[Theorem 2.2.24]{abraham1978foundationsMR0515141}.

\begin{lemma}\label{lem2covarianttensorfield}
	Let $M$ be a $C^1$ manifold and $X_t$ be a time-dependent $C^1$ vector field on $M$ with flow $\varphi_{t_1,t_0}^{X}$. If $A$ is a covariant tensor field on $M$, then $\mathcal{L}_{X_t}A=0$ for each $t$ if and only if $\left(\varphi_{t_1,t_0}^{X}\right)^*A=A$ for each pair of $t_0,t_1$.
\end{lemma}

The following three lemmas are easy to prove. Lemma \ref{lem2rightinverseisopen} will be used in the proofs of Proposition \ref{prop3rightinv} and Proposition \ref{prop3rightinvAone}, Lemma \ref{lem2openkeepnonmeagre} and Lemma \ref{lem2smoothmeagre} will be used in the ``meagre" parts of the proofs of three main theorems.

\begin{lemma}\label{lem2rightinverseisopen}
	Let $f:A\to B$ be a continuous homomorphism between topological groups. If $f$ has a locally continuous right inverse $g$, i.e. there is an open set $U\subset B$ and a continuous map $g: U\to A$ such that $f\circ g=\Id$, then $f$ is an open map.
\end{lemma}

\begin{lemma}\label{lem2openkeepnonmeagre}
	Let $f:A\to B$ be a continuous open map between topological spaces. $M\subset A$. If $f(M)$ meagre in $B$, then $M$ is also meagre in $A$. In other words, continuous open map preserves non-meagreness.
\end{lemma}

\begin{lemma}\label{lem2smoothmeagre}
	Let $f:M \to N$ be a smooth map between smooth manifolds. If $\dim M<\dim N$, then $f(M)$ is meagre in $N$.
\end{lemma}

\section{The Lie groups and Lie algebras related to the automorphism groups of the main theorems}\label{sectionthelie}
In this section we investigate two classes of objects related to the groups of the main theorems. The first is the sets consist of Taylor polynomials of order $m$ of the automorphisms in the groups, we prove these sets are complex Lie groups and we will calculate their dimensions. The second is the ``Lie algebras" of the groups of the main theorems, we prove they have the so called ``density property". From now on to the end of this paper we assume $m\ge 1$ is an integer unless otherwise stated.

Let $\Pnm$ be the complex linear space consisting of polynomial maps from $\C^n$ to $\C^n$ of degree $\le m$  fixing 0, i.e.
\begin{multline*}
	\Pnm:=\{P=(p_1,\dots,p_n): p_j\in \C[z_1,\dots,z_n] ,\ \deg p_j\le m, \ p_j(0)=0 \ \text{for all}\ j\},
\end{multline*}
and let
\begin{align*}
	\Anm:=\{P\in \Pnm: \det \D P(0)\neq 0\}.
\end{align*}
Then $\Anm$ is an open set of $\Pnm$ and by Corollary \ref{coro2coefficient} $\Anm$ is a complex Lie group with the multiplicative operation $*$:
\begin{align*}
	P*Q:=\text{terms of degree} \ \le m \ \text{of} \ P\circ Q.
\end{align*}

The proofs in this section involve the following two complex linear spaces.
\begin{itemize}
	\item
	The complex linear space consists of the $m$-homogeneous polynomials in $\C[z_1,\dots,z_n]$, it has a basis $\{z^\alpha: \alpha\in \N^n, \ \Vert\alpha\Vert_1=m\}$, hence its dimension is
	\begin{align}\label{for3dimhomo}
		\left(\begin{array}{c}
			n+m-1 \\
			n-1
		\end{array}\right).
	\end{align}
	\item
	The complex linear space consists of the $m$-homogeneous divergence-free polynomial maps from $\C^n$ to $\C^n$, it has a basis
	\begin{multline}\label{for3divfreebasis}
		\{z^\alpha \mathrm{e}_k: 1\le k\le n, \ \alpha\in \N^n, \ \Vert\alpha\Vert_1=m, \ \alpha_k=0\}\cup \\ \{(1+\alpha_n) z^\alpha z_k\mathrm{e}_k-(1+\alpha_k) z^\alpha z_n\mathrm{e}_n: \ 1\le k\le n-1, \ \alpha\in \N^n, \  \Vert\alpha\Vert_1=m-1\},
	\end{multline}
	where $\{\mathrm{e}_1, \dots, \mathrm{e}_n\}$ is the standard basis of $\C^n$, hence its dimension is
	\begin{align}\label{for3dimdivfree}
		n\left(\begin{array}{c}
			n+m-2 \\
			n-2
		\end{array}\right)+(n-1)\left(\begin{array}{c}
			n+m-2 \\
			n-1
		\end{array}\right).
	\end{align}
\end{itemize}
To prove (\ref{for3dimdivfree}) we need (\ref{for3dimhomo}) and the following equality which we have proved in the proof of Corollary \ref{coro2freesubgroup}:
\begin{align}\label{for3equality}
	\left(\begin{array}{c}
		k \\
		k
	\end{array}\right)+
	\left(\begin{array}{c}
		k+1 \\
		k
	\end{array}\right)+\dots+
	\left(\begin{array}{c}
		l \\
		k
	\end{array}\right)=
	\left(\begin{array}{c}
		l+1 \\
		k+1
	\end{array}\right), \ l\ge k\ge 0.
\end{align}

\

From now on, we use the symbol $F_{m,a}$ ($m\ge 1$) to represent the Taylor polynomial of order $m$ at point $a$ without constant term of the holomorphic map $F$ (whatever the dimensions of $F$ are), i.e.
\begin{align*}
	F_{m,a}(z):=\sum_{\substack{\alpha\in \N^n-\{0\} \\ \Vert\alpha\Vert_1\le m}}\frac{1}{\alpha!}\frac{\partial^\alpha F}{\partial z^\alpha}(a)z^\alpha.
\end{align*}
Note that $F_{m,a}\in \Pnm$ and
\begin{align*}
	F(z+a)=F(a)+F_{m,a}(z)+O(|z|^{m+1}), \ z\to 0.
\end{align*}
If $a=0$ we also denote $\Trm(F):=F\mo$. The following lemma which will be used implicitly many times provides a useful technique to calculate the jet of a holomorphic map.
\begin{lemma}\label{lem3jetcalculate}
	If $F_j,G_j: \C^n\to \C^n$ are holomorphic maps fixing 0 and $(F_j)\mo=(G_j)\mo$ for $j=1,\dots,k$, then
	\begin{align*}
		\left(F_k\circ \dots \circ F_1\right)_{\mo}=\left(G_k\circ \dots \circ G_1\right)_{\mo}.
	\end{align*}
	If $m\ge 2$ and $P_j: \C^n\to \C^n$ are $m$-homogeneous polynomial maps for $j=1,\dots,k$, then
	\begin{align*}
		\left((z+P_k)\circ \dots \circ (z+P_1)\right)_{\mo}=z+P_1+\dots+P_k
	\end{align*}
\end{lemma}
\begin{proof}
	The first part is just a simple application of Corollary \ref{coro2coefficient}. For the last part, use the induction on $k$.
\end{proof}

For simplicity of the proof of the first main theorem, we consider the subgroup
\begin{align*}
	\Autwcn_I:= \{F\in \Autwcn: \D F(0)=I_n\},
\end{align*}
where $I_n$ is the identity matrix of order $n$. This is actually a subgroup since every automorphism in $\Autwcn$ fixes $0\in \C^n$. Also, it contains $\Autwcn_E$ as a subgroup. Assume $F:=(f_1\dots,f_n)\in \Autwcn_I$ and $P=(p_1,\dots,p_n):=F\mo$, then $P\in \Anm$ and by (\ref{for1preserveomega}) we have
\begin{gather*}
	f_j=p_j+O(|z|^{m+1}), \ z\to 0, \\
	p_j=z_j+O(|z|^2), \ z\to 0, \\
	z_1\dots z_n\det \D F= f_1\dots f_n,
\end{gather*}
for all $j$, they follow
\begin{gather}
	p_j=z_j+z_jO(|z|), \ z\to 0, \label{for3leftEinvariant} \\
	\det \D P= \frac{p_1\dots p_n}{z_1\dots z_n}+ O(|z|^m), \ z\to 0. \label{for3preservew}
\end{gather}
for all $j$. (To see (\ref{for3leftEinvariant}) just note that $z_j|f_j$.) If moreover $F\in \Autwcn_E$, then
\begin{gather}\label{for3fixE}
	p_j=z_j+z_1\dots z_nO(1), \ z\to 0.
\end{gather}
for all $j$. These encourage us to introduce the following definitions.
\begin{definition}\label{def3liegroup}
	Define $\Awnm_I$ as the set consisting of polynomial maps $P\in \Anm$ satisfying ($\ref{for3preservew}$) and ($\ref{for3leftEinvariant}$), and $\Awnm_E$ as the set consisting of polynomial maps $P\in \Anm$ satisfying ($\ref{for3preservew}$) and ($\ref{for3fixE}$).
\end{definition}

\begin{remark}\label{rmk3example}
	$\mathrm{A}_\omega(n,1)_I=\mathrm{A}_\omega(n,1)_E=\dots=\mathrm{A}_\omega(n,n-1)_E=\{z\}$ are single point sets. If $P\in \Awnm_I$ ($\Awnm_E$) then $P_{k,0}\in \mathrm{A}_\omega(n,k)_I$ ($\mathrm{A}_\omega(n,k)_E$) for any $1\le k\le m$.
\end{remark}

The main results in this section are the following three propositions which serve for the proofs of the first two main theorems.

\begin{proposition}\label{prop3liegroupdim}
	$\Awnm_I$ and $\Awnm_E$ are both closed complex Lie subgroups of $\Anm$ with dimensions
	\begin{gather*}
		\dim \Awnm_I=(n-1)\left(\begin{array}{c}
			n+m-1 \\
			n
		\end{array}\right)-n+1, \\
		\dim \Awnm_E=n\left(\begin{array}{c}
			m-1 \\
			n-1
		\end{array}\right)+(n-1)
		\left(\begin{array}{c}
			m-1 \\
			n
		\end{array}\right).
	\end{gather*}
\end{proposition}
\begin{proof}
	Firstly we prove that $\Awnm_I$ is a subgroup of $\Anm$, that is to say, $(P\circ Q)\mo, (P^{-1})\mo \in \Awnm_I$ if $P,Q\in \Awnm_I$. (Note that by Lemma \ref{lem3jetcalculate} the inverse element of $P$ in the group $\Anm$ is $(P^{-1})\mo$.) Denote
	\begin{gather*}
		F=(f_1,\dots,f_n):=(P\circ Q)\mo, \ G=(g_1,\dots,g_n):=(P^{-1})\mo, \\
		P=(p_1,\dots,p_n), \ Q=(q_1,\dots,q_n), \ P^{-1}=(h_1,\dots,h_n),
	\end{gather*}
	then $z_j|p_j,q_j$ for all $j$ and
	\begin{align*}
		\det \D P=\frac{p_1\dots p_n}{z_1\dots z_n}+O(|z|^m), \ \ \ \det \D Q=\frac{q_1\dots q_n}{z_1\dots z_n}+O(|z|^m),
	\end{align*}
	as $z\to 0$. Thus $z_j|f_j$ and $z_j|g_j$ for all $j$ by Corollary \ref{coro2inverse}, and
	\begin{align*}
		\det \D F&=\det \left(\D(P\circ Q)+O(|z|^m)\right)\\
		&=\det \D P(Q)\det \D Q+O(|z|^m)\\
		&=\left(\frac{p_1(Q)\dots p_n(Q)}{q_1\dots q_n}+O(|Q|^m)\right)\left(\frac{q_1\dots q_n}{z_1\dots z_n}+O(|z|^m)\right)+O(|z|^m)\\
		&=\frac{p_1(Q)\dots p_n(Q)}{z_1\dots z_n}+O(|z|^m)\\
		&=\frac{(f_1+z_1O(|z|^m))\dots(f_n+z_nO(|z|^m))}{z_1\dots z_n}+O(|z|^m)\\
		&=\frac{f_1\dots f_n}{z_1\dots z_n}+O(|z|^m), \ \ \ z\to 0, \\
		\det \D G&=\det \left(\D(P^{-1})+O(|z|^m)\right)\\
		&=\left(\det \D P(P^{-1})\right)^{-1}+O(|z|^m)\\
		&=\frac{h_1\dots h_n}{z_1\dots z_n+h_1\dots h_nO(|P^{-1}|^m)}+O(|z|^m)\\
		&=\frac{h_1\dots h_n}{z_1\dots z_n+z_1\dots z_nO(|z|^m)}+O(|z|^m)\\
		&=\frac{h_1\dots h_n}{z_1\dots z_n}\frac{1}{1+O(|z|^m)}+O(|z|^m)\\
		&=\frac{h_1\dots h_n}{z_1\dots z_n}+O(|z|^m)\\
		&=\frac{(g_1+z_1O(|z|^m))\dots (g_n+z_nO(|z|^m))}{z_1\dots z_n}+O(|z|^m)\\
		&=\frac{g_1\dots g_n}{z_1\dots z_n}+O(|z|^m), \ \ \ z\to 0.
	\end{align*}
	Therefore $(P\circ Q)\mo=F\in \Awnm_I, \ (P^{-1})\mo=G \in \Awnm_I$ and hence $\Awnm_I$ is a subgroup of $\Anm$, but $\Awnm_I$ is a closed complex subvariety of $\Anm$ by its definition, so $\Awnm_I$ is a closed complex Lie subgroup of $\Anm$ by the famous closed subgroup theorem.
	
	The proof of the case of $\Awnm_E$ is almost the same as the above, we will not repeat this work again. The two dimension formulas will be proved at the end of this section since we need the next two propositions, so we must point out here that we do not use these two dimension formulas in this section.
\end{proof}

\begin{proposition}\label{prop3liealgebras}
	Let $m\ge 2$ and $P=(p_1,\dots,p_n): \C^n\to \C^n$ be an $m$-homogeneous polynomial map. Then
	\begin{itemize}
		\item [(1)]
		$z+P\in \mathrm{A}_\omega(n,m)_I$ if and only if $z_j|p_j$ for all $j$ and
		\begin{align*}
			\mathrm{div} P:=\sum_{j=1}^n \frac{\partial p_j}{\partial z_j}=\sum_{j=1}^n \frac{p_j}{z_j}.
		\end{align*}
		These $P$'s form a complex linear space of dimension
		\begin{align*}
			(n-1)\left(\begin{array}{c}
				n+m-2 \\
				n-1
			\end{array}\right)
		\end{align*}
		with a basis
		\begin{multline*}
			\{z^\alpha z_k\mathrm{e}_k: 1\le k\le n, \ \alpha\in \N^n, \ \Vert\alpha\Vert_1=m-1, \ \alpha_k=0 \}\cup \\ \{\alpha_l z^\alpha z_k\mathrm{e}_k - \alpha_k z^\alpha z_l\mathrm{e}_l: \alpha\in \N^n,\  \Vert\alpha\Vert_1=m-1, \ \min_{\alpha_j\neq 0} \{j\}=: k< l\le n, \ \alpha_l\neq 0\}.
		\end{multline*}
		\item [(2)]
		$z+P\in \mathrm{A}_\omega(n,m)_E$ if and only if $z_1\dots z_n|p_j$ for all $j$ and
		\begin{align*}
			\mathrm{div} P=\sum_{j=1}^n \frac{p_j}{z_j}, \ \text{or equivalently,}\ \sum_{j=1}^n \frac{\partial}{\partial z_j}\left(\frac{p_j}{z_1\dots z_n}\right)=0.
		\end{align*}
		These $P$'s form a complex linear space with a basis
		\begin{multline*}
			\{z^\alpha z_k\mathrm{e}_k: 1\le k\le n, \ \alpha\in \N^n, \ \Vert\alpha\Vert_1=m-1, \ \alpha_1,\dots,\hat{\alpha_k},\dots,\alpha_n>0, \ \alpha_k=0 \}\cup \\ \{\alpha_n z^\alpha z_k\mathrm{e}_k-\alpha_k z^\alpha z_n\mathrm{e}_n: 1\le k\le n-1, \ \alpha\in (\N^+)^n, \  \Vert\alpha\Vert_1=m-1\},
		\end{multline*}
		hence its dimension is
		\begin{align*}
			n\left(\begin{array}{c}
				m-2 \\
				n-2
			\end{array}\right)+(n-1)
			\left(\begin{array}{c}
				m-2 \\
				n-1
			\end{array}\right).
		\end{align*}
	\end{itemize}
\end{proposition}
\begin{proof}
	(1) By the definition of $\Awnm_I$, $z+P\in\Awnm_I$ if and only if $z_j|p_j$ for each $j$ and
	\begin{align*}
		\det\left(I_n+\left(\frac{\partial p_i}{\partial z_j}\right)_{n\times n}\right)=\left(1+\frac{p_1}{z_1}\right)\dots\left(1+\frac{p_n}{z_n}\right)+O(|z|^m), \ z\to 0.
	\end{align*}
	This is equivalent to $z_j|p_j$ for each $j$ and
	\begin{align*}
		1+\sum_{j=1}^n\frac{\partial p_j}{\partial z_j}+O(|z|^{2m-2}) =1+\sum_{j=1}^n\frac{p_j}{z_j}+O(|z|^{2m-2})+O(|z|^{m}), \ z\to 0,
	\end{align*}
	but $2m-2\ge m$, thus
	\begin{align*}
		\sum_{j=1}^n \frac{\partial p_j}{\partial z_j}=\sum_{j=1}^n \frac{p_j}{z_j}.
	\end{align*}
	These $P$'s obviously form a complex linear space, assume
	\begin{align*}
		p_j=z_j\sum_{\substack{\alpha\in \N^n \\ \Vert\alpha\Vert_1= m-1}}a_{j\alpha}z^\alpha, \ \ \  j=1,\dots,n,
	\end{align*}
	then
	\begin{align*}
		\sum_{j=1}^n\left(\frac{\partial p_j}{\partial z_j}-\frac{p_j}{z_j}\right)=\sum_{j=1}^n\sum_{\substack{\alpha\in \N^n \\ \Vert\alpha\Vert_1= m-1}}\alpha_ja_{j\alpha}z^\alpha=\sum_{\substack{\alpha\in \N^n \\ \Vert\alpha\Vert_1=m-1}}\left(\sum_{j=1}^n\alpha_ja_{j\alpha}\right)z^\alpha.
	\end{align*}
	Thus $P$ is in this complex linear space if and only if the following system of $\left(\begin{array}{c}
		n+m-2 \\
		n-1
	\end{array}\right)$ independent linear equations on $n\left(\begin{array}{c}
		n+m-2 \\
		n-1
	\end{array}\right)$ variables $\{a_{j\alpha}\}$ holds:
	\begin{align*}
		\sum_{j=1}^n\alpha_ja_{j\alpha}=0, \ \ \ \alpha\in \N^n, \ \Vert\alpha\Vert_1= m-1.
	\end{align*}
	Therefore the dimension of the solution space is $(n-1)\left(\begin{array}{c}
		n+m-2 \\
		n-1
	\end{array}\right)$ and obviously it has a basis
	\begin{multline*}
		\bigcup_{\substack{\alpha\in \N^n \\ \Vert\alpha\Vert_1=m-1}}\bigg(\big\{a_{j\alpha}=1,\ \text{other variables} =0: \alpha_j=0\big\}\cup\\
		\big\{a_{k\alpha}=\alpha_l,\ a_{l\alpha}=-\alpha_k,\ \text{other variables} =0: \ k=\min_{\alpha_j\neq 0}\{j\}, \ k<l\le n, \ \alpha_l\neq 0\big\} \bigg)    \end{multline*}
	This basis exactly corresponds to the basis in the proposition.
	
	(2) The proof of the first half of (2) is almost the same as (1), and the last half is a simple application of (\ref{for3divfreebasis}) and (\ref{for3dimdivfree}).
\end{proof}

\begin{remark}
	Recall that we call a Lie subalgebra $\mathfrak{g}$ of $\mathcal{X}_\mathcal{O}(M)$ ($\mathcal{X}_\mathcal{O}(M)$ is the Lie algebra of the holomorphic vector fields on complex manifold $M$.) has the density property if $\{X\in \mathfrak{g}: X \text{\ is complete in real time}\}$ generates a dense Lie subalgebra of $\mathfrak{g}$. In this viewpoint, we in fact show in Proposition (\ref{prop3liealgebras}) that the following two Lie subalgebras of $\mathcal{X}_\mathcal{O}(\C^n)$ both have the density property:
	\begin{gather*}
		\mathfrak{g_1}:=\left\{X=(X_1,\dots,X_n)\in \mathcal{X}_\mathcal{O}(\C^n): z_j|X_j\ \text{for every}\ j, \ \mathrm{div}X=\sum_{j=1}^n\frac{X_j}{z_j}\right\}, \\
		\mathfrak{g_2}:=\left\{X=(X_1,\dots,X_n)\in \mathfrak{g_1}: z_1\dots z_n|X_j\ \text{for every}\ j\right\}.
	\end{gather*}
	(It can be verified that $\mathfrak{g_1}, \mathfrak{g_2}$ are actually Lie subalgebras of $\mathcal{X}_\mathcal{O}(\C^n)$ and the basis elements in Proposition (\ref{prop3liealgebras}) are actually complete vector fields with flows of type (\ref{for1simpleaut}).) Varolin noticed the density property of $\mathfrak{g_2}$ (see \cite[Proposition 5.15]{varolin2001thedensityMR1829353}). He gave a proof of a similar result which just involves the shears fields, i.e. the infinitesimal generators of the one parameter subgroups of type (\ref{for1addtishear}) or (\ref{for1multishear}), but it is not enough to prove that $\mathfrak{g_2}$ has the density property if we just consider the shear fields, one must use the infinitesimal generators of the one parameter subgroups of type (\ref{for1simpleaut}). As shown in our proof, it is not necessary to use the Lie bracket. 
\end{remark}

\begin{proposition}\label{prop3rightinv}
	The restrictions of the truncation maps
	\begin{gather*}
		\Trm|_{\Autwcn_I}: \Autwcn_I\to \Awnm_I, \\
		\Trm|_{\Autwcn_E}: \Autwcn_E\to \Awnm_E
	\end{gather*}
	are both group homomorphisms and have continuous right inverses, hence they are both surjective open maps.
\end{proposition}
\begin{proof}
	By Lemma \ref{lem3jetcalculate} the two truncation maps are actually group homomorphisms. Now we use the induction to prove $\Trm|_{\Autwcn_I}: \Autwcn_I\to \Awnm_I$ has a continuous right inverse $C_m$. For the case of $m=1$, $\mathrm{A}_\omega(n,1)_I=\{z\}$ is a single point set, just set $C_1(z)=\Id\in \Autwcn_I$. Assume $m\ge 2$ and $\mathrm{Tr}_{m-1}|_{\Autwcn_I}: \Autwcn_I\to \mathrm{A}_\omega(n,m-1)_I$ has a continuous right inverse $C_{m-1}$ now. At first let
	\begin{align*}
		H_1,\dots,H_{N}
	\end{align*}
	be the ordered basis elements in Proposition \ref{prop3liealgebras} (1). Let $P\in \Awnm_I$, then it can be verified that $P_{m-1,0}\in\mathrm{A}_\omega(n,m-1)_I$, and $P_{m-1,0}=\mathrm{Tr}_{m-1}\circ C_{m-1}(P_{m-1,0})=(C_{m-1}(P_{m-1,0}))_{m-1,0}$. Thus $$\left(P\circ C_{m-1}(P_{m-1,0})^{-1}\right)_{m-1,0}=z$$ and hence
	\begin{align*}
		\left(P\circ C_{m-1}(P_{m-1,0})^{-1}\right)_{m,0}=z+Q
	\end{align*}
	where $Q$ is an $m$-homogeneous polynomial map. By $P\in \Awnm_I$ and $C_{m-1}(P_{m-1,0})^{-1}\in \Autwcn_I$, we can verify that $z+Q\in \Awnm_I$; and hence by Proposition \ref{prop3liealgebras}, there is a unique representation of complex linear combination
	\begin{align*}
		Q=\sum_{j=1}^{N}c_jH_j.
	\end{align*}
	Construct $F_1,\dots,F_{N}\in \Autwcn_I$ as follows:
	\begin{itemize}
		\item
		if $H_j(z)=z^\alpha z_k\mathrm{e}_k$, then let
		\begin{align*}
			F_j(z)=\left(z_1, \dots, z_{k-1}, z_ke^{c_jz^\alpha}, z_{k+1}, \dots , z_n \right),
		\end{align*}
		\item
		if $H_j(z)=\alpha_l z^\alpha z_k\mathrm{e}_k - \alpha_k z^\alpha z_l\mathrm{e}_l$, then let
		\begin{align*}
			F_j(z)=\left(z_1, \dots, z_{k-1}, z_ke^{c_j\alpha_l z^\alpha}, z_{k+1}, \dots , z_{l-1}, z_le^{-c_j\alpha_k z^\alpha}, z_{l+1},\dots,  z_n\right).
		\end{align*}
	\end{itemize}
	Then $(F_j)\mo=z+c_jH_j$ for every $j$. Let
	\begin{align*}
		C_m(P):=F_1\circ \dots \circ F_{N}\circ C_{m-1}(P_{m-1,0}),
	\end{align*}
	then $C_m(P)\in \Autwcn_I$, and by Lemma \ref{lem3jetcalculate} we have
	\begin{align*}
		\Trm(C_m(P))&=C_m(P)\mo=\left(F_1\circ \dots \circ F_{N}\circ C_{m-1}(P_{m-1,0})\right)\mo\\
		&=\left((z+c_1H_1)\circ \dots \circ (z+c_{N}H_{N})\circ C_{m-1}(P_{m-1,0})\right)\mo\\
		&=\left((z+c_1H_1+ \dots+c_{N}H_{N})\circ C_{m-1}(P_{m-1,0})\right)\mo\\
		&=\left((z+Q)\circ C_{m-1}(P_{m-1,0})\right)\mo\\
		&=\left(P\circ C_{m-1}(P_{m-1,0})^{-1}\circ C_{m-1}(P_{m-1,0})\right)\mo=P.
	\end{align*}
	Thus $C_m$ is a right inverse of $\Trm|_{\Autwcn_I}$ and hence $\Trm|_{\Autwcn_I}$ is surjective. To see the continuity of $C_m$, just note that every $c_j$ and hence $F_j$ continuously depends on $P$. Finally $\Trm|_{\Autwcn_I}$ is an open map by Lemma \ref{lem2rightinverseisopen}.
	
	The proof of the case of $\Trm|_{\Autwcn_E}$ is almost the same as above, we will not repeat this work again.
\end{proof}

To prove the last main theorem, we need another complex Lie group $\Aonenm$ introduced by Anders\'en and Lempert (\cite{andersen1992onthegroupMR1185588}, please also refer to \cite{lin2023variousMR4563862}):
\begin{align*}
	\Aonenm:=\{P\in \Anm: \det \D P=1+O(|z|^m), \ z\to 0\}.
\end{align*}
This is a closed complex Lie subgroup of $\Anm$ and
\begin{align}
	\dim \Aonenm=n\left(\begin{array}{c}
		n+m \\
		n
	\end{array}\right)-n-	\left(\begin{array}{c}
		n+m-1 \\
		n
	\end{array}\right).  \label{for3dimAonenm}
\end{align}
Also $\Aonenm$ has the properties similarly to Proposition \ref{prop3liealgebras} and Proposition \ref{prop3rightinv}:
\begin{itemize}
	\item [(1)]
	Let $m\ge 2$ and $P=(p_1,\dots,p_n): \C^n\to \C^n$ be an $m$-homogeneous polynomial map. Then $z+P\in \Aonenm$ if and only if $\mathrm{div}P=0$, i.e. $P$ is divergence-free. These $P$'s form a complex linear space with a basis
	\begin{align}\label{for3divfreebasis2}
		\left\{(\alpha(1)\cdot z)^mv(1),\ \dots,\ (\alpha(N_m)\cdot z)^mv(N_m)\right\}
	\end{align}
	where $N_m$ is (\ref{for3dimdivfree}), $\alpha(j)\in \Z^n$, $v(j)\in \C^n$ such that $\alpha(j)\cdot v(j)=0$ for all $j$.
	\item [(2)]
	The truncation map
	\begin{gather*}
		\Trm|_{\Autonecn}: \Autonecn\to \Aonenm
	\end{gather*}
	is well defined, it is a group homomorphism and has a continuous right inverse, hence it is a surjective open map.
\end{itemize}
Part (1) is proved by Anders\'en for the case of all $\alpha(j)\in \C^n$ (\cite{andersen1990volumeMR1048723}, or \cite[Lemma 4.9.9]{forstneric2017bookMR3700709}), but we require all $\alpha(j)\in \Z^n$, this is just a small improvement and the proof is almost identical, we omit the details and only point out the two key auxiliary facts: every divergence-free polynomial map homogeneous of degree $m$ can be written as
\[
\sum_{i<j}\big((\partial_j\psi_{ij})\text{e}_i-(\partial_i\psi_{ij})\text{e}_j\big)
\]
for some polynomials $\psi_{ij}$ homogeneous of degree $m+1$, and every such $\psi_{ij}$ is a finite complex linear combination of polynomials $(\alpha\cdot z)^{m+1}$ with $\alpha\in\Z^n$, the required orthogonality then follows from
$\alpha\cdot(\alpha_j\text{e}_i-\alpha_i\text{e}_j)=0$. Part (2) is proved by Anders\'en and Lempert (\cite{andersen1992onthegroupMR1185588}), but we need a stronger result. Consider the subgroup of $\Autonecn$:
\begin{multline*}
	\Autonecn_{0,\Z^n}:=\{F\in \Autonecn: F(0)=0, \ F(z+\Z^n)=F(z)+\Z^n\ \text{for each}\ z\}.
\end{multline*}
We have
\begin{proposition}\label{prop3rightinvAone}
	The truncation map
	\begin{gather*}
		\Trm|_{\Autonecn_{0,\Z^n}}: \Autonecn_{0,\Z^n}\to \Aonenm
	\end{gather*}
	is a group homomorphism and has a locally continuous right inverse, hence it is an open map.
\end{proposition}
\begin{proof}
	By Lemma \ref{lem3jetcalculate} the truncation map is actually a group homomorphism. Now we use the induction to prove that $\Trm|_{\Autonecn_{0,\Z^n}}$ has a locally continuous right inverse $C_m: V_m\to \Autonecn_{0,\Z^n}$ where
	\begin{align*}
		V_m:=\{P\in \Aonenm: \text{all the leading principal minors of }\D P(0) \neq 0\}.
	\end{align*}
	$V_m$ is actually a nonempty open subset of $\Aonenm$ since $z\in V_m$.
	
	If $m=1$, then $\mathrm{A}_1(n,1)=\SL(n,\C)$, thus
	\begin{align*}
		V_1:=\{A\in \SL(n,\C): \text{all the leading principal minors of A} \neq 0\}.
	\end{align*}
	The famous LDU-factorization provides a homeomorphism
	\begin{align*}
		V_1&\to L_n\times D_n\times U_n, \\
		A&\mapsto BDC,
	\end{align*}
	where
	\begin{gather*}
		B=\begin{pmatrix}
			1      &        &           & \\
			b_{21} & 1      &           & \\
			\vdots & \ddots & \ddots    & \\
			b_{n1} & \dots & b_{n,n-1} & 1
		\end{pmatrix}, \
		D=\begin{pmatrix}
			d_1  &        & \\
			& \ddots &  \\
			&        &  d_{n}
		\end{pmatrix}, \
		C=\begin{pmatrix}
			1   & c_{12} & \dots & c_{1n} \\
			& \ddots & \ddots & \vdots  \\
			&        &   1    & c_{n-1,n}\\
			&        &        & 1
		\end{pmatrix},
	\end{gather*}
	and $L_n$ ($U_n$) is the space of unit lower (upper) triangular matrices, $D_n$ is the space of the diagonal matrices with determinant 1. Let $E_{kl}$ be the matrix with $(k,l)$ entry 1 and other entries 0, we factorize $B,C$ further as following:
	\begin{gather*}
		B=(I_n+b_{21}E_{21})\dots(I_n+b_{n1}E_{n1})\dots(I_n+b_{n,n-1}E_{n,n-1}), \\
		C=(I_n+c_{1n}E_{1n})\dots(I_n+c_{n-1,n}E_{n-1,n})\dots(I_n+c_{12}E_{12}).
	\end{gather*}
	By the equality
	\begin{align*}
		\begin{pmatrix}
			x & \\
			& x^{-1}
		\end{pmatrix}=\begin{pmatrix}
			1 & 1 \\
			& 1
		\end{pmatrix}\begin{pmatrix}
			1    & \\
			x-1  & 1
		\end{pmatrix}\begin{pmatrix}
			1 &  -x^{-1}\\
			&  1
		\end{pmatrix}\begin{pmatrix}
			1       & \\
			x(1-x)  & 1
		\end{pmatrix}
	\end{align*}
	we can factorize $D$ further as
	\begin{align*}
		D=\begin{pmatrix}
			d_1  &          &    &        & \\
			& d_1^{-1} &    &        & \\
			&          &  1 &        & \\
			&          &    & \ddots & \\
			&          &    &        & 1
		\end{pmatrix}\begin{pmatrix}
			1  &          &    &        & \\
			& d_1d_2   &    &        & \\
			& & (d_1d_2)^{-1} &   & \\
			&          &    & \ddots & \\
			&          &    &        & 1
		\end{pmatrix}\cdot\\
		\begin{pmatrix}
			1  &          &    &        & \\
			& \ddots   &    &        & \\
			&          &  1 &        & \\
			& & & d_1\dots d_{n-1} & \\
			& & & & (d_1\dots d_{n-1})^{-1}
		\end{pmatrix}\\
		=(I_n+E_{12})(I_n+(d_1-1)E_{21})(I_n-d_1^{-1}E_{12})(I_n+d_1(1-d_1)E_{21})\dots \\
		(I_n+E_{n-1,n})(I_n+(d_1\dots d_{n-1}-1)E_{n,n-1})(I_n-(d_1\dots d_{n-1})^{-1}E_{n-1,n})\\
		(I_n+d_1\dots d_{n-1}(1-d_1\dots d_{n-1})E_{n,n-1}).
	\end{align*}
	Thus we can factorize $A\in V_1$ to a finite product of the matrices of the form $I_n+cE_{kl}$ where $c\in \C, \ 1\le k\neq l\le n$:
	\begin{align*}
		A=BDC=(I_n+b_{21}E_{21})\dots (I_n+c_{12}E_{12}),
	\end{align*}
	and this factorization is continuous on $V_1$. Note that for every $ I_n+cE_{kl}$, the map
	\begin{align*}
		F^{c,k,l}(z):=z+\frac{c}{2\pi i}\left(e^{2\pi iz_l}-1\right)\mathrm{e}_k
	\end{align*}
	is in $\Autonecn_{0,\Z^n}$ and $\D F^{c,k,l}(0)=I_n+cE_{kl}$, thus for $A$ as above, there is a
	\begin{align*}
		C_1(A):=F^{b_{21},2,1}\circ\dots\circ F^{c_{12},1,2}\in \Autonecn_{0,\Z^n}
	\end{align*}
	such that
	\begin{align*}
		\mathrm{Tr}_1(C_1(A))=\D(C_1(A))(0)=A.
	\end{align*}
	Obviously $C_1(A)$ continuously depends on $A$, hence we obtain a locally continuous right inverse $C_1: V_1\to \Autonecn_{0,\Z^n}$ of $\mathrm{Tr}_1|_{\Autonecn_{0,\Z^n}}$.
	
	Assume $m\ge 2$ and $\mathrm{Tr}_{m-1}|_{\Autonecn_{0,\Z^n}}: \Autonecn_{0,\Z^n}\to \mathrm{A}_1(n,m-1)$ has a locally continuous right inverse $C_{m-1}: V_{m-1}\to \Autonecn_{0,\Z^n}$ now. Let $P\in V_m\subset \Aonenm$, then it can be verified that $P_{m-1,0}\in V_{m-1}$, and $P_{m-1,0}=\mathrm{Tr}_{m-1}\circ C_{m-1}(P_{m-1,0})=(C_{m-1}(P_{m-1,0}))_{m-1,0}$. Thus $\left(P\circ C_{m-1}(P_{m-1,0})^{-1}\right)_{m-1,0}=z$ and hence
	\begin{align*}
		\left(P\circ C_{m-1}(P_{m-1,0})^{-1}\right)_{m,0}=z+Q
	\end{align*}
	where $Q$ is an $m$-homogeneous polynomial map. By $P\in \Aonenm$ and $C_{m-1}(P_{m-1,0})^{-1}\in \Autonecn$ we can verify that $z+Q\in \Aonenm$ and hence $\mathrm{div}Q=0$, thus by (\ref{for3divfreebasis2}) there is a unique representation of complex linear combination
	\begin{align*}
		Q=\sum_{j=1}^{N_m}c_j(\alpha(j)\cdot z)^mv(j).
	\end{align*}
	For $j=1,\dots,N_m$ let
	\begin{align*}
		F_j(z)=z+\frac{c_j}{(2\pi i)^m}\left(e^{2\pi i \alpha(j)\cdot z}-1\right)^mv_j,
	\end{align*}
	then $F_j\in\Autonecn_{0,\Z^n}$ and $(F_j)\mo=z+c_j(\alpha(j)\cdot z)^mv(j)$ for every $j$. Let
	\begin{align*}
		C_m(P):=F_1\circ \dots \circ F_{N_m}\circ C_{m-1}(P_{m-1,0})
	\end{align*}
	then $C_m(P)\in \Autonecn_{0,\Z^n}$ and by Lemma \ref{lem3jetcalculate} we have
	\begin{align*}
		\begin{split}
			\Trm(C_m(P))&=C_m(P)\mo=\left(F_1\circ \dots \circ F_{N_m}\circ C_{m-1}(P_{m-1,0})\right)\mo\\
			&=
			\bigg((z+c_1(\alpha(1)\cdot z)^mv(1))\circ \dots \circ \\
			&\quad \quad (z+c_{N_m}(\alpha(N_m)\cdot z)^mv(N_m))\circ C_{m-1}(P_{m-1,0})\bigg)\mo \\
			&=\bigg((z+c_1(\alpha(1)\cdot z)^mv(1)+ \dots+c_{N_m}(\alpha(N_m)\cdot z)^mv(N_m))\circ \\
			&\quad \quad C_{m-1}(P_{m-1,0})\bigg)\mo\\
			&=\left((z+Q)\circ C_{m-1}(P_{m-1,0})\right)\mo\\
			&=\left(P\circ C_{m-1}(P_{m-1,0})^{-1}\circ C_{m-1}(P_{m-1,0})\right)\mo=P.
		\end{split}
	\end{align*}
	Thus $C_m: V_m\to \Autonecn_{0,\Z^n}$ is a locally right inverse of $\Trm|_{\Autonecn_{0,\Z^n}}$. To see the continuity of $C_m$, just note that every $c_j$ and hence $F_j$ continuously depends on $P$. Finally $\Trm|_{\Autonecn_{0,\Z^n}}$ is an open map by Lemma \ref{lem2rightinverseisopen}.
\end{proof}


We conclude this section by proving the two dimension formulas in Proposition \ref{prop3liegroupdim}.
\begin{proof}[\bf{Proof of the two dimension formulas in Proposition \ref{prop3liegroupdim}}]
	For any $m\ge 2$, consider the map
	\begin{align*}
		\mathrm{Tr}_{m-1}|_{\Awnm_I}: \Awnm_I\to \mathrm{A}_\omega(n,m-1)_I.
	\end{align*}
	This map is well defined by Remark \ref{rmk3example} and is a group homomorphism by Lemma \ref{lem3jetcalculate}. It is also surjective since for any $P\in \mathrm{A}_\omega(n,m-1)_I$ we have $\Trm(C_{m-1}(P))\in \Awnm_I$ ($C_{m-1}$ is a right inverse of $\mathrm{Tr}_{m-1}|_{\Autwcn_I}$ by Proposition \ref{prop3rightinv}.) and
	\begin{align*}
		\mathrm{Tr}_{m-1}(\Trm(C_{m-1}(P)))=\mathrm{Tr}_{m-1}(C_{m-1}(P))=P.
	\end{align*}
	Thus
	\begin{align*}
		\dim \Awnm_I=\dim \mathrm{A}_\omega(n,m-1)_I+\dim \mathrm{Ker}\left(\mathrm{Tr}_{m-1}|_{\Awnm_I}\right),
	\end{align*}
	but
	\begin{align*}
		\mathrm{Ker}\left(\mathrm{Tr}_{m-1}|_{\Awnm_I}\right)=\{z+P\in \Awnm_I: P\ \text{is}\ m\text{-homogeneous}\},
	\end{align*}
	hence by Proposition \ref{prop3liealgebras}
	\begin{align*}
		\dim \mathrm{Ker}\left(\mathrm{Tr}_{m-1}|_{\Awnm_I}\right)=(n-1)\left(\begin{array}{c}
			n+m-2 \\
			n-1
		\end{array}\right)
	\end{align*}
	for any $m\ge 2$. Therefore by (\ref{for3equality}) for any $m\ge 1$
	\begin{align*}
		\dim \Awnm_I&=\dim \mathrm{A}_\omega(n,1)_I+\sum_{j=2}^m\left(\dim \mathrm{A}_\omega(n,j)_I-\dim \mathrm{A}_\omega(n,j-1)_I\right)\\
		&=0+\sum_{j=2}^m\dim \mathrm{Ker}\left(\mathrm{Tr}_{j-1}|_{\mathrm{A}_\omega(n,j)_I}\right)\\
		&=\sum_{j=2}^m(n-1)\left(\begin{array}{c}
			n+j-2 \\
			n-1
		\end{array}\right)\\
		&=(n-1)\left(\begin{array}{c}
			n+m-1 \\
			n
		\end{array}\right)-n+1.
	\end{align*}
	
	The proof of $\dim \Awnm_E$ is similar, we just give a simple calculation here:
	\begin{align*}
		\dim \Awnm_E&=\dim \mathrm{A}_\omega(n,1)_E+\sum_{j=2}^m\left(\dim \mathrm{A}_\omega(n,j)_E-\dim \mathrm{A}_\omega(n,j-1)_E\right)\\
		&=0+\sum_{j=2}^m\dim \mathrm{Ker}\left(\mathrm{Tr}_{j-1}|_{\mathrm{A}_\omega(n,j)_E}\right)\\
		&=\sum_{j=2}^m\left(n\left(\begin{array}{c}
			j-2 \\
			n-2
		\end{array}\right)+(n-1)
		\left(\begin{array}{c}
			j-2 \\
			n-1
		\end{array}\right)\right)\\
		&=n\left(\begin{array}{c}
			m-1 \\
			n-1
		\end{array}\right)+(n-1)
		\left(\begin{array}{c}
			m-1 \\
			n
		\end{array}\right).
	\end{align*}
\end{proof}

\section{Proofs of the main theorems}\label{sectionproofs}

In this section we prove the main theorems. For proving the first main theorem, we need the following lemmas.
\begin{lemma}\label{lem4holoform}
	For any $f\in \mathcal{O}^*((\Cs)^n)$ there is a unique $\alpha\in \Z^n$ such that $f(z)=z^\alpha e^{g(z)}$ for some $g\in \mathcal{O}((\Cs)^n)$.
\end{lemma}
\begin{proof}
	Because $f(e^{z_1},\dots,e^{z_n})\in \mathcal{O}^*(\C^n)$, there is an $r\in \mathcal{O}(\C^n)$ such that $f(e^{z_1},\dots,e^{z_n})=e^{r(z)}$, thus $e^{r(z+2\pi i\mathrm{e}_j)}=e^{r(z)}$ for any $j=1,\dots,n$ and hence $r(z+2\pi i\mathrm{e}_j)-r(z)=2\alpha_j\pi i$ for some $\alpha_j\in \Z$, or equivalently,
	\begin{align*}
		r(z+2\pi i\mathrm{e}_j)-\alpha_j(z_j+2\pi i)=r(z)-\alpha_jz_j.
	\end{align*}
	It follows that $r(z)-\alpha_jz_j$ has period $2\pi i$ in $z_j$ for $j=1,\dots,n$ and hence $r(z)-\alpha_1z_1-\dots-\alpha_nz_n$ has period $2\pi i$ in each variable, thus
	\begin{align*}
		r(z)-\alpha_1z_1-\dots-\alpha_nz_n=g(e^{z_1},\dots,e^{z_n})
	\end{align*}
	for some $g\in \mathcal{O}(\Csn)$. Therefore
	\begin{align*}
		f(e^{z_1},\dots,e^{z_n})=e^{r(z)}&=e^{\alpha_1z_1+\dots+\alpha_nz_n+g(e^{z_1},\dots,e^{z_n})}\\
		&=(e^{z_1})^{\alpha_1}\dots(e^{z_n})^{\alpha_n}e^{g(e^{z_1},\dots,e^{z_n})}
	\end{align*}
	and hence $f(z)=z^\alpha e^{g(z)}$. To see the uniqueness of the $\alpha$, we assume there is another $\beta\in \Z^n$ such that $f(z)=z^\beta e^{h(z)}$ for some $h\in \mathcal{O}((\Cs)^n)$, then $z^\alpha e^{g(z)}=f(z)=z^\beta e^{h(z)}$, or equivalently,
	\begin{align*}
		z^{\alpha-\beta}=e^{h(z)-g(z)},
	\end{align*}
	but this equality holds if and only if $\alpha=\beta$, thus the $\alpha$ is unique.
\end{proof}


\begin{lemma}\label{lem4autoform}
	For any $F\in \Autwcn$ there exists a unique even permutation $\sigma$ of $\{1,\dots,n\}$ such that $F$ has form as
	\begin{align*}
		z\mapsto \left(z_{\sigma(1)}e^{g_1(z)},\dots,z_{\sigma(n)}e^{g_n(z)}\right)
	\end{align*}
	where $g_j\in \mathcal{O}(\C^n)$ for each $j$. Thus $\left(\D F(0)\right)_{ij}=\delta_{\sigma(i)j}e^{g_i(0)}$ for $1\le i,j\le n$ where $\delta_{ij}$ is the Kronecker symbol, and hence $\D F(0)$ as a linear map is the composition $H\circ T_\sigma$ where $T_\sigma$ is (\ref{for1evenpermutation}) and $H(z)=\left(z_1e^{g_1(0)},\dots,z_ne^{g_n(0)}\right)$ which is of type (\ref{for1generalaut}).
\end{lemma}
\begin{proof}
	Denote $F=(f_1,\dots,f_n)$ and $F^{-1}=(r_1,\dots,r_n)$. By $F|_{\Csn}\in \Autcsn$ we have $f_j|_{\Csn}, r_j|_{\Csn}\in \mathcal{O}^*(\Csn)$ for $j=1,\dots,n$, thus by Lemma \ref{lem4holoform} we have
	\begin{align*}
		f_j|_{\Csn}=z_1^{a_{j1}}\dots z_n^{a_{jn}}e^{g_j}, \ \ \ r_j|_{\Csn}=z_1^{b_{j1}}\dots z_n^{b_{jn}}e^{s_j}
	\end{align*}
	for some $A:=(a_{ij})_{n\times n}, B:=(b_{ij})_{n\times n}\in \mathrm{M}_n(\Z)$ and $g_j,s_j\in \mathcal{O}(\Csn)$. Moreover $A,B\in \mathrm{M}_n(\N)$ and $g_j,s_j\in \mathcal{O}(\C^n)$ since $f_j,r_j\in \mathcal{O}(\C^n)$. Composite $F$ and $F^{-1}$ we have
	\begin{align*}
		z_j|_{\Csn}=z_1^{c_{j1}}\dots z_n^{c_{jn}}e^{a_{j1}s_1+\dots+a_{jn}s_n+g_j\circ F^{-1}}
	\end{align*}
	where $(c_{ij})_{n\times n}=AB$. By the uniqueness part of Lemma \ref{lem4holoform} we have $c_{ij}=\delta_{ij}$ and hence $AB=I_n$, but $A,B\in \mathrm{M}_n(\N)$, thus every row of $A,B$ has only an entry 1 and other entries 0, every column of $A,B$ has only an entry 1 and other entries 0. In other words, $A,B$ as linear maps are permutation maps. Denote $\sigma$ as the permutation corresponding to $A$, then
	\begin{align*}
		F(z)=\left(z_{\sigma(1)}e^{g_1(z)},\dots,z_{\sigma(n)}e^{g_n(z)}\right)
	\end{align*}
	and hence $\left(\D F(0)\right)_{ij}=\delta_{\sigma(i)j}e^{g_i(0)}$ for $1\le i,j\le n$. To see $\sigma$ is even, just note that $F^*\omega=\omega$ follows that $\det \D F=e^{g_1+\dots+g_n}$, and $\det \D F(0)=\mathrm{sgn} (\sigma)\cdot e^{g_1(0)+\dots+g_n(0)}$. The uniqueness of $\sigma$ is obvious.
\end{proof}

\begin{proof}[\bf{Proof of Theorem \ref{mainthm1}}]
	\textit{``meagre" part:}
	
	Step 1. Let $G$ be the subgroup generated by the automorphisms of types (\ref{for1generalaut}) and (\ref{for1evenpermutation}). What we need to prove is that $G$ is meagre in $\Autwcn$, this is the case if the subgroup
	\begin{align*}
		G_I:= \{F\in G: \D F(0)=I_n\}
	\end{align*}
	is meagre in $\Autwcn_I$. This is because the map (is well defined by Lemma \ref{lem4autoform})
	\begin{align*}
		\gamma: \Autwcn\to E_n\times \Autwcn_I, \ F\mapsto \left(\D F(0), \D F(0)^{-1}F\right)
	\end{align*}
	is a homeomorphism and $\gamma(G)=E_n\times G_I$ where $E_n:=\{\D F(0): F\in \Autwcn\}$, thus $G$ is meagre in $\Autwcn$ if and only if $E_n\times G_I$ is meagre in $E_n\times \Autwcn_I$, this is the case if $G_I$ is meagre in $\Autwcn_I$. Now we prove $\gamma$ is actually a homeomorphism and $\gamma(G)=E_n\times G_I$. (1) $\gamma$ is bijective since it has an obvious inverse $(D,F)\mapsto D\circ F$. (2) Obviously $F_n\to F$ as $n\to \infty$ if and only if $\D F_n(0)\to \D F(0)$ and $\D F_n(0)^{-1}F_n\to \D F(0)^{-1}F$ as $n\to \infty$. (3) If $F\in \Autwcn$, then $F\in G$ if and only if $\D F(0)^{-1}F\in G_I$ since $\D F(0), \D F(0)^{-1}\in G$ by Lemma \ref{lem4autoform}.
	
	Step 2. What we need to prove is $G_I$ is meagre in $\Autwcn_I$, but $G_I$ is generated by the automorphisms of type (\ref{for1generalaut}) with condition $a_0=0$, i.e.
	\begin{align}\label{for4generalaut0}
		z\mapsto \left(z_1e^{c_1\sum_{\alpha\in \N^n-\{0\}}a_\alpha z^\alpha},\dots,z_ne^{c_n\sum_{\alpha\in \N^n-\{0\}}a_\alpha z^\alpha} \right)
	\end{align}
	where $a_\alpha =0$ if $c\cdot \alpha:=\sum c_j\alpha_j\neq 0$. To see this, note that if $H$ is of type (\ref{for1generalaut}) and $T_\sigma$ is of type (\ref{for1evenpermutation}), then $H\circ T_\sigma=T_\sigma\circ H_1$ for another $H_1$ which is also of type (\ref{for1generalaut}). Thus if $F=F_1\circ \dots \circ F_k\in G_I$ where each $F_j$ is of type (\ref{for1generalaut}) or (\ref{for1evenpermutation}), then we can push those $F_j$'s of type (\ref{for1evenpermutation}) to the far left, and hence we have $F=T_\sigma\circ \tilde{F_1}\circ \dots \circ \tilde{F_l}$ where $T_\sigma$ is of type (\ref{for1evenpermutation}) and each $\tilde{F_j}$ is of type (\ref{for1generalaut}). This implies that $T_\sigma=I_n$ (or say $T_\sigma=\Id$) since $\D F(0)=I_n$ and each $\D \tilde{F_j}(0)$ is diagonal. We still need to show $F=\tilde{F_1}\circ \dots \circ \tilde{F_l}$ can be written as a finite composition of the automorphisms of type (\ref{for4generalaut0}). To see this, note that (1) each $\tilde{F_j}$ can be written as $\tilde{F_j}=\D \tilde{F_j}(0)\overline{F_j}$ where $\D \tilde{F_j}(0)$ is diagonal and $\overline{F_j}:=\D \tilde{F_j}(0)^{-1}\tilde{F_j}$ is of type (\ref{for4generalaut0}), (2) if $H$ is of type (\ref{for4generalaut0}) and $D\in \GL(n,\C)$ is diagonal, then $H\circ D=D\circ H_1$ for another $H_1$ which is also of type (\ref{for4generalaut0}). Thus we can push each $\D \tilde{F_j}(0)$ in $F=\D \tilde{F_1}(0)\overline{F_1}\circ\dots\circ \D \tilde{F_l}(0)\overline{F_l}$ to the far left hence we obtain $F=D\circ \hat{F_1}\circ \dots \circ \hat{F_l}$ where $D\in \GL(n,\C)$ is diagonal and each $\hat{F_j}$ is of type (\ref{for4generalaut0}). This implies that $D=I_n$ (or say $D=\Id$) since $\D F(0)=\D \hat{F_1}(0)=\dots=\D \hat{F_l}(0)=I_n$.
	
	Step 3. What we need to prove is $G_I$ -- the subgroup generated by the automorphisms of type (\ref{for4generalaut0}) -- is meagre in $\Autwcn_I$. Now we parameterize $G_I$. Note that by Theorem \ref{thm2freeabelian} there are only countably many nonzero free abelian subgroups of rank $\le n-1$ of $\Z^n$, denote these subgroups by $\{\mathcal{A}_j\}_{j\ge 1}$ and for each $j\ge 1$ define the parameter space:
	\begin{align*}
		\mathcal{P}_j:=V_j\times \left\{ \sum_{\alpha\in \N^n\cap \mathcal{A}_j-\{0\}} a_\alpha z^\alpha \in \mathcal{O}(\C^n) \right\}
	\end{align*}
	where
	\begin{align*}
		V_j:=\left\{ c\in \C^n: c\cdot \alpha=0 \ \text{for all}\ \alpha\in \N^n\cap \mathcal{A}_j\right\}
	\end{align*}
	is a complex linear subspace of $\C^n$. If $(c,f)\in \mathcal{P}_j$ for some $j$, denote $F^{c,f}$ as the map
	\begin{align*}
		F^{c,f}:=\left(z_1e^{c_1f},\dots,z_ne^{c_nf}\right).
	\end{align*}
	Obviously $F^{c,f}$ is an automorphism of type (\ref{for4generalaut0}), conversely every automorphism of type (\ref{for4generalaut0}) can be represented in this form. Therefore if we define
	\begin{align*}
		\Phi_j: \left(\mathcal{P}_1\times \dots \times \mathcal{P}_j\right)^j&\to \Autwcn_I, \\
		\left(c(1),f_1,c(2),f_2,\dots,c(j^2),f_{j^2}\right)&\mapsto F^{c(j^2),f_{j^2}}\circ \dots \circ F^{c(2),f_2}\circ F^{c(1),f_1}
	\end{align*}
	for each $j\ge 1$, then the union of the images $\cup_{j\ge 1}\mathrm{Im}(\Phi_j)=G_I$ (Note that the identity map $\Id$ can be produced in any $\mathcal{P}_j$). Hence to prove $G_I$ is meagre in $\Autwcn_I$ we just need to prove each $\mathrm{Im}(\Phi_j)$ is meagre in $\Autwcn_I$.
	
	Step 4. Fix a $j$, choose an appropriate $m\in \N^+$ and construct the following maps
	\begin{align*}
		\xymatrix{\left(\mathcal{M}_1\times \dots \times \mathcal{M}_j\right)^j \ar@<.5ex>[d]^(0.5)\iota  \\ \ar@<.5ex>[u]^(0.5)\pi \left(\mathcal{P}_1\times \dots \times \mathcal{P}_j\right)^j  \ar@<.5ex>[r]^(.55){\Phi_j} & \Autwcn_I  \ar@<.5ex>[r]^{\Trm} & \Awnm_I}
	\end{align*}
	such that
	\begin{itemize}
		\item [(i)]
		Each $\mathcal{M}_k$ is a subset of $\mathcal{P}_k$ and $\iota$ is the inclusion map, $\mathcal{M}_k$'s are also complex manifolds with $\dim \left(\mathcal{M}_1\times \dots \times \mathcal{M}_j\right)^j<\dim \Awnm_I$.
		\item [(ii)]
		$\Trm\circ \Phi_j\circ \iota: \left(\mathcal{M}_1\times \dots \times \mathcal{M}_j\right)^j\to \Awnm_I$ is a smooth map.
		\item [(iii)]
		$\Trm\circ \Phi_j=\Trm\circ \Phi_j\circ \iota\circ \pi$.
	\end{itemize}
	We now proceed with the proof and leave the details of these maps to the end of this proof. By (i), (ii) and Lemma \ref{lem2smoothmeagre} $\mathrm{Im}(\Trm\circ \Phi_j\circ \iota)$ is meagre in $\Awnm_I$, by (iii) $\mathrm{Im}(\Trm\circ \Phi_j)=\mathrm{Im}(\Trm\circ \Phi_j\circ \iota\circ \pi)=\mathrm{Im}(\Trm\circ \Phi_j\circ \iota)$ and hence $\mathrm{Im}(\Trm\circ \Phi_j)$ is meagre in $\Awnm_I$, by Lemma \ref{lem2openkeepnonmeagre} and Proposition \ref{prop3rightinv} $\mathrm{Im}(\Phi_j)$ is meagre in $\Autwcn_I$, this proves what we want.
	
	Step 5. Finally we give the details in step 4. We choose a sufficiently large integer $m$ such that
	\begin{align*}
		nj^2+j^2\left( \begin{array}{c}
			m+n-2 \\
			n-1
		\end{array}\right)< (n-1)\left(\begin{array}{c}
			n+m-1 \\
			n
		\end{array}\right)-n+1.
	\end{align*}
	This can be always done since the Left-hand side $=O(m^{n-1})$ but the Right-hand side $=O(m^n)$. For $k=1,\dots, j$ let
	\begin{align*}
		\mathcal{M}_k:= \left\{(c,f)\in \mathcal{P}_k: f\ \text{is a polynomial}, \ \deg f\le m-1\right\},
	\end{align*}
	then $\mathcal{M}_k$ is a subset of $\mathcal{P}_k$ and also a complex manifold such that
	\begin{align*}
		\dim \mathcal{M}_k\le n+\left( \begin{array}{c}
			m+n-2 \\
			n-1
		\end{array}\right)
	\end{align*}
	by Corollary \ref{coro2freesubgroup}, and hence
	\begin{align*}
		\dim \left(\mathcal{M}_1\times \dots \times \mathcal{M}_j\right)^j&\le nj^2+j^2\left( \begin{array}{c}
			m+n-2 \\
			n-1
		\end{array}\right)\\
		&<(n-1)\left(\begin{array}{c}
			n+m-1 \\
			n
		\end{array}\right)-n+1=\dim \Awnm_I
	\end{align*}
	by Proposition \ref{prop3liegroupdim}, thus (i) holds. By Corollary \ref{coro2coefficient} $$\Trm\circ \Phi_j\circ \iota: \left(\mathcal{M}_1\times \dots \times \mathcal{M}_j\right)^j\to \Awnm_I$$ is a smooth map, thus (ii) holds. Finally we define $\pi$ as
	\begin{align*}
		\pi (\xi):=\left( c(1),(f_1)_{m-1,0},c(2),(f_2)_{m-1,0},\dots, c(j^2),(f_{j^2})_{m-1,0}\right)
	\end{align*}
	where $\xi=\left( c(1),f_1,c(2),f_2,\dots, c(j^2),f_{j^2}\right)\in \left(\mathcal{P}_1\times \dots \mathcal{P}_j\right)^j$. Note that $F^{c,f}$ and $F^{c,f_{m-1,0}}$ have the same Taylor polynomials of order $m$ at 0, hence by Lemma \ref{lem3jetcalculate} we have
	\begin{align*}
		\Trm\circ\Phi_j(\xi)&=\Phi_j(\xi)_{\mo}=\left( F^{c(j^2),f_{j^2}}\circ \dots \circ F^{c(2),f_2}\circ F^{c(1),f_1} \right)_{\mo} \\
		&=\left( F^{c(j^2),(f_{j^2})_{m-1,0}} \circ \dots \circ F^{c(2),(f_2)_{m-1,0}}\circ F^{c(1),(f_1)_{m-1,0}} \right)_{\mo} \\
		&=\Phi_j(\iota \circ \pi(\xi))_{\mo}=\Trm \circ \Phi_j\circ \iota\circ \pi(\xi)
	\end{align*}
	for any $\xi=\left( c(1),f_1,c(2),f_2,\dots, c(j^2),f_{j^2}\right)\in \left(\mathcal{P}_1\times \dots \mathcal{P}_j\right)^j$, thus (iii) holds. This completes the proof of the ``meagre" part.
	
	\
	
	\textit{``dense" part:}
	
	Step 1. Assume $F\in \Autwcn$, by Lemma \ref{lem4autoform} there exists a unique $T_\sigma$ of type (\ref{for1evenpermutation}) such that $T_\sigma\circ F$ has form as
	\begin{align*}
		z\mapsto \left(z_{1}e^{g_1(z)},\dots,z_{n}e^{g_n(z)}\right)
	\end{align*}
	where $g_j\in \mathcal{O}(\C^n)$. Note that $\D (T_\sigma\circ F)(0)=\mathrm{diag}\left(e^{g_1(0)},\dots,e^{g_n(0)}\right)$ as a linear map is a composition of the $n$ maps
	\begin{align*}
		z\mapsto \left(z_1,\dots,z_{j-1},z_je^{g_j(0)},z_{j+1},\dots,z_n\right), \ j=1,\dots,n. 	
	\end{align*}
	Let $H:=\D (T_\sigma\circ F)(0)^{-1} T_\sigma\circ F$, then $H\in \Autwcn_I$. What we need to prove is that $H$ can be compactly approximated by finite compositions of the automorphisms of types
	\begin{gather}\label{for4specialaut1}
		z\mapsto \left(z_1, \dots, z_{k-1}, z_ke^{az^\alpha}, z_{k+1}, \dots , z_n \right),
	\end{gather}
	where $1\le k\le n, \ a\in \C, \ \alpha\in \N^n$ such that $\alpha_k=0$ and
	\begin{gather}\label{for4specialaut2}
		z\mapsto \left(z_1, \dots, z_{k-1}, z_ke^{a\alpha_l z^\alpha}, z_{k+1}, \dots , z_{l-1}, z_le^{-a\alpha_k z^\alpha}, z_{l+1},\dots,  z_n\right),
	\end{gather}
	where $1\le k<l\le n, \ a\in \C, \ \alpha\in \N^n$ such that $\alpha_k, \alpha_l>0$.
	
	Step 2. Define
	\begin{align*}
		H_t(z):=\begin{cases}
			z, & t=0,  \\
			t^{-1}H(tz), & 0<t\le 1.
		\end{cases}
	\end{align*}
	Then $H_t(z)$ is smooth in $(t,z)$ and $H_t\in \Autwcn_I$ for all $t$. Let
	\begin{align*}
		X_{t_0}(z):=\frac{d}{dt}\bigg|_{t=t_0}H_t\circ H_{t_0}^{-1}(z)
	\end{align*}
	where $(t_0,z)\in [0,1]\times \C^n$, then $X$ is a time-dependent holomorphic vector field with flow $\varphi_{t_1,t_0}^X$ such that $\varphi_{t,0}^X=H_t$ for $t\in [0,1]$. By Lemma \ref{lem2vectorfieldpiece}, the sequence
	\begin{align*}
		\left\{\Gamma_k:=\varphi_\frac{1}{k}^{X_\frac{k-1}{k}}\circ \dots \varphi_\frac{1}{k}^{X_\frac{1}{k}}\circ \varphi_\frac{1}{k}^{X_0}\right\}_{k\ge 1}	
	\end{align*}
	compactly converges to $\varphi_{1,0}^{X}=H$. Thus to prove $H$ can be compactly approximated by finite compositions of the automorphisms of types (\ref{for4specialaut1}) and (\ref{for4specialaut2}), we just need to prove $\varphi_t^{X_{t_0}}$ can be compactly approximated by finite compositions of the automorphisms of types (\ref{for4specialaut1}) and (\ref{for4specialaut2}) for any $t,t_0\in[0,1]$.
	
	Step 3. By $H_{t}\in \Autwcn_I$ we have $\omega=H_{t}^*\omega=\left(\varphi_{t,0}^X\right)^*\omega$ for $t\in [0,1]$, and hence
	\begin{align*}
		\left(\varphi_{t_1,t_0}^X\right)^*\omega=\left(\varphi_{t_1,0}^X\circ \varphi_{0,t_0}^X\right)^*\omega=\left(\left(\varphi_{t_0,0}^X\right)^{-1}\right)^* \left(\varphi_{t_1,0}^X\right)^*\omega=\omega
	\end{align*}
	for any $t_0,t_1$, thus by Lemma \ref{lem2covarianttensorfield}
	\begin{align*}
		\left(\mathrm{div}_\omega X_{t_0}\right)\omega=d(X_{t_0}\lrcorner \ \omega)=\mathcal{L}_{X_{t_0}}\omega=0
	\end{align*}
	for any $t_0$. Denote by $X_{t_0}=(V_1,\dots,V_n)$, then
	\begin{align*}
		0=\mathrm{div}_\omega X_{t_0}=\sum_{j=1}^n\left(\frac{\partial V_j }{\partial z_j}-\frac{V_j}{z_j}\right),
	\end{align*}
	this also implies that $z_j|V_j$ for all $j$, and hence
	\begin{align}\label{for4homodiv}
		z_j|(V_j)_m, \ \ \ \sum_{j=1}^n\left(\frac{\partial (V_j)_m }{\partial z_j}-\frac{(V_j)_m}{z_j}\right)=0
	\end{align}
	for any $j=1,\dots,n$ and $m\ge 1$ where $\left(X_{t_0}\right)_m:=\left((V_1)_m,\dots,(V_n)_m\right)$ is the $m$-homogeneous part of $X_{t_0}$. By Lemma \ref{lem2vectorfieldapprox}, the sequence $\{\varphi_t^{\sum_{m=1}^k(X_{t_0})_m}\}_{k\ge 1}$ compactly converges to $\varphi_t^{X_{t_0}}$ for any $t_0,t$, thus we just need to prove $\varphi_t^{\sum_{m=1}^k(X_{t_0})_m}$ can be compactly approximated by finite compositions of the automorphisms of types (\ref{for4specialaut1}) and (\ref{for4specialaut2}) for any $k\ge 1$ and $t_0,t\in [0,1]$.
	
	Step 4. By $\D{H_t}(0)=\D{H}(0)=I_n$ for any $t$ and the definition of $X_t$ we know that $X_{t_0}$ has no linear term for any $t_0$, i.e. $(X_{t_0})_1=0$. By (\ref{for4homodiv}) and Proposition \ref{prop3liealgebras}, for any $m\ge 2$ $(X_{t_0})_m$ can be written as a finite sum of the vector fields of the forms
	\begin{align}\label{for4vectorfield1}
		az^\alpha z_k\mathrm{e}_k
	\end{align}
	where $a\in \C, \ 1\le k\le n, \ \alpha\in \N^n, \ \Vert\alpha\Vert_1=m-1, \ \alpha_k=0$, and
	\begin{align}\label{for4vectorfield2}
		a\alpha_l z^\alpha z_k\mathrm{e}_k - a\alpha_k z^\alpha z_l\mathrm{e}_l
	\end{align}
	where $a\in \C, \ \alpha\in \N^n,\  \Vert\alpha\Vert_1=m-1, \ \alpha_k, \alpha_l> 0$. But (\ref{for4vectorfield1}) is a complete vector field with time $t$ map
	\begin{align*}
		z\mapsto \left(z_1, \dots, z_{k-1}, z_ke^{atz^\alpha}, z_{k+1}, \dots , z_n \right),
	\end{align*}
	which is an automorphism of type (\ref{for4specialaut1}), and (\ref{for4vectorfield2}) is a complete vector field with time $t$ map
	\begin{align*}
		z\mapsto \left(z_1, \dots, z_{k-1}, z_ke^{a\alpha_l tz^\alpha}, z_{k+1}, \dots , z_{l-1}, z_le^{-a\alpha_k t z^\alpha}, z_{l+1},\dots,  z_n\right),
	\end{align*}
	which is an automorphism of type (\ref{for4specialaut2}), thus by Lemma \ref{lem2vectorfieldsum} $\varphi_t^{\sum_{m=1}^k(X_{t_0})_m}$ can be compactly approximated by finite compositions of the automorphisms of types (\ref{for4specialaut1}) and (\ref{for4specialaut2}). This completes the whole proof.
\end{proof}

Next we prove the second main theorem, this is almost the same as the proof of the first main theorem.
\begin{proof}[\bf{Proof of Theorem \ref{mainthm2}}]
	\textit{``meagre" part:}
	
	Step 1. Let $G_E$ be the subgroup generated by the automorphisms of types (\ref{for1generalaut}) with condition (\ref{for1conditfixE}). What we need to prove is that $G_E$ is meagre in $\Autwcn_E$. Now we parameterize $G_E$. Note that by Theorem \ref{thm2freeabelian} there are only countably many nonzero free abelian subgroups of rank $\le n-1$ of $\Z^n$, denote these subgroups by $\{\mathcal{A}_j\}_{j\ge 1}$ and for each $j\ge 1$ define the parameter space:
	\begin{align*}
		\begin{split}
			\mathcal{P}_j:=\bigg\{ \left(c,\sum_{\alpha\in \N^n\cap \mathcal{A}_j-\{0\}} a_\alpha z^\alpha \right): c\in \C^n,\ c\cdot \alpha=0 \ \text{for all}\ \alpha\in \N^n\cap \mathcal{A}_j,\ \\
			\sum a_\alpha z^\alpha\in \mathcal{O}(\C^n), \ z_1\dots z_n|c_jz_j\sum a_\alpha z^\alpha, \ j=1,\dots,n \bigg\}.
		\end{split}
	\end{align*}
	If $(c,f)\in \mathcal{P}_j$ for some $j$, denote by $F^{c,f}$ as the map
	\begin{align*}
		F^{c,f}:=\left(z_1e^{c_1f},\dots,z_ne^{c_nf}\right).
	\end{align*}
	Obviously $F^{c,f}$ is an automorphism of type (\ref{for1generalaut}) with condition (\ref{for1conditfixE}), conversely every automorphism of type (\ref{for1generalaut}) with condition (\ref{for1conditfixE}) can be represented in this form. Therefore if we define
	\begin{align*}
		\Phi_j: \left(\mathcal{P}_1\times \dots \times \mathcal{P}_j\right)^j&\to \Autwcn_E, \\
		\left(c(1),f_1,c(2),f_2,\dots,c(j^2),f_{j^2}\right)&\mapsto F^{c(j^2),f_{j^2}}\circ \dots \circ F^{c(2),f_2}\circ F^{c(1),f_1}
	\end{align*}
	for each $j\ge 1$, then the union of the images $\cup_{j\ge 1}\mathrm{Im}(\Phi_j)=G_E$ (Note that the identity map $\Id$ can be produced in any $\mathcal{P}_j$). Hence to prove $G_E$ is meagre in $\Autwcn_E$, we just need to prove each $\mathrm{Im}(\Phi_j)$ is meagre in $\Autwcn_E$.
	
	Step 2. Fix a $j$, choose an appropriate $m\in \N^+$ and construct the following maps
	\begin{align*}
		\xymatrix{\left(\mathcal{M}_1\times \dots \times \mathcal{M}_j\right)^j \ar@<.5ex>[d]^(0.5)\iota \\ \ar@<.5ex>[u]^(0.5)\pi \left(\mathcal{P}_1\times \dots \times \mathcal{P}_j\right)^j  \ar@<.5ex>[r]^(.55){\Phi_j} & \Autwcn_E  \ar@<.5ex>[r]^{\Trm} & \Awnm_E}
	\end{align*}
	such that
	\begin{itemize}
		\item [(i)]
		Each $\mathcal{M}_k$ is a subset of $\mathcal{P}_k$ and $\iota$ is the inclusion map, $\mathcal{M}_k$'s are also complex analytic sets with $\dim \left(\mathcal{M}_1\times \dots \times \mathcal{M}_j\right)^j<\dim \Awnm_E$.
		\item [(ii)]
		$\Trm\circ \Phi_j\circ \iota$ is smooth on every complex-analytic stratum of $\left(\mathcal{M}_1\times \dots \times \mathcal{M}_j\right)^j$. 
		\item [(iii)]
		$\Trm\circ \Phi_j=\Trm\circ \Phi_j\circ \iota\circ \pi$.
	\end{itemize}
	We now proceed with the proof and leave the details of these maps to the end of this proof. Because every complex analytic set is a finite union of smooth stratum, by (i), (ii) and Lemma \ref{lem2smoothmeagre} $\mathrm{Im}(\Trm\circ \Phi_j\circ \iota)$ is meagre in $\Awnm_E$, by (iii) $\mathrm{Im}(\Trm\circ \Phi_j)=\mathrm{Im}(\Trm\circ \Phi_j\circ \iota\circ \pi)=\mathrm{Im}(\Trm\circ \Phi_j\circ \iota)$ and hence $\mathrm{Im}(\Trm\circ \Phi_j)$ is meagre in $\Awnm_E$, by Lemma \ref{lem2openkeepnonmeagre} and Proposition \ref{prop3rightinv} $\mathrm{Im}(\Phi_j)$ is meagre in $\Autwcn_E$, this proves what we want.
	
	Step 3. Finally we give the details in step 2. We choose a sufficiently large integer $m$ such that
	\begin{align*}
		nj^2+j^2\left( \begin{array}{c}
			m+n-2 \\
			n-1
		\end{array}\right)<n\left(\begin{array}{c}
			m-1 \\
			n-1
		\end{array}\right)+(n-1)
		\left(\begin{array}{c}
			m-1 \\
			n
		\end{array}\right).
	\end{align*}
	This can be always done since the Left-hand side $=O(m^{n-1})$ but the Right-hand side $=O(m^n)$. For $k=1,\dots, j$ let
	\begin{align*}
		\mathcal{M}_k:= \left\{(c,f)\in \mathcal{P}_k: f\ \text{is a polynomial}, \ \deg f\le m-1\right\},
	\end{align*}
	then $\mathcal{M}_k$ is a subset of $\mathcal{P}_k$ and also a complex analytic subset of $\C^n\times \mathrm{P}(n,m-1)$, by Corollary \ref{coro2freesubgroup} we have
	\begin{align*}
		\dim \mathcal{M}_k\le n+\left( \begin{array}{c}
			m+n-2 \\
			n-1
		\end{array}\right)
	\end{align*}
	and hence
	\begin{align*}
		\dim \left(\mathcal{M}_1\times \dots \times \mathcal{M}_j\right)^j&\le nj^2+j^2\left( \begin{array}{c}
			m+n-2 \\
			n-1
		\end{array}\right)\\
		&<n\left(\begin{array}{c}
			m-1 \\
			n-1
		\end{array}\right)+(n-1)
		\left(\begin{array}{c}
			m-1 \\
			n
		\end{array}\right)\\
		&=\dim \Awnm_E
	\end{align*}
	by Proposition \ref{prop3liegroupdim}, thus (i) holds. By Corollary \ref{coro2coefficient} each component of $\Trm\circ \Phi_j\circ \iota$ is a polynomial, and because every complex analytic set can decompose as a finite union of smooth stratum, we have that (ii) holds. Finally we define $\pi$ as
	\begin{align*}
		\pi (\xi):=\left( c(1),(f_1)_{m-1,0},c(2),(f_2)_{m-1,0},\dots, c(j^2),(f_{j^2})_{m-1,0}\right)
	\end{align*}
	where $\xi=\left( c(1),f_1,c(2),f_2,\dots, c(j^2),f_{j^2}\right)\in \left(\mathcal{P}_1\times \dots \mathcal{P}_j\right)^j$. Note that $F^{c,f}$ and $F^{c,f_{m-1,0}}$ have the same Taylor polynomials of order $m$ at 0, hence by Lemma \ref{lem3jetcalculate} we have
	\begin{align*}
		\Trm\circ\Phi_j(\xi)&=\Phi_j(\xi)_{\mo}=\left( F^{c(j^2),f_{j^2}}\circ \dots \circ F^{c(2),f_2}\circ F^{c(1),f_1} \right)_{\mo} \\
		&=\left( F^{c(j^2),(f_{j^2})_{m-1,0}} \circ \dots \circ F^{c(2),(f_2)_{m-1,0}}\circ F^{c(1),(f_1)_{m-1,0}} \right)_{\mo} \\
		&=\Phi_j(\iota \circ \pi(\xi))_{\mo}=\Trm \circ \Phi_j\circ \iota\circ \pi(\xi)
	\end{align*}
	for any $\xi=\left( c(1),f_1,c(2),f_2,\dots, c(j^2),f_{j^2}\right)\in \left(\mathcal{P}_1\times \dots \mathcal{P}_j\right)^j$, thus (iii) holds. This completes the proof of the ``meagre" part.
	
	\
	
	\textit{``dense" part:}
	
	Step 1. Assume $H\in \Autwcn_E$, what we need to prove is that $H$ can be compactly approximated by finite compositions of the automorphisms of types
	\begin{gather}\label{for4specialaut11}
		z\mapsto \left(z_1, \dots, z_{k-1}, z_ke^{az^\alpha}, z_{k+1}, \dots , z_n \right),
	\end{gather}
	where $1\le k\le n, \ a\in \C, \ \alpha\in \N^n$ such that $\alpha_1,\dots, \hat{\alpha^k}, \dots, \alpha_n>0, \ \alpha_k=0$ and
	\begin{gather}\label{for4specialaut22}
		z\mapsto \left(z_1, \dots, z_{k-1}, z_ke^{a\alpha_n z^\alpha}, z_{k+1}, \dots , z_{n-1},  z_ne^{-a\alpha_k z^\alpha}\right),
	\end{gather}
	where $1\le k\le n-1, \ a\in \C, \ \alpha\in (\N^+)^n$. Define
	\begin{align*}
		H_t(z):=\begin{cases}
			z, & t=0,  \\
			t^{-1}H(tz), & 0<t\le 1.
		\end{cases}
	\end{align*}
	Then $H_t(z)$ is smooth in $(t,z)$ and $H_t\in \Autwcn_E$ for all $t$. Let
	\begin{align*}
		X_{t_0}(z):=\frac{d}{dt}\bigg|_{t=t_0}H_t\circ H_{t_0}^{-1}(z)
	\end{align*}
	where $(t_0,z)\in [0,1]\times \C^n$, then $X$ is a time-dependent holomorphic vector field with flow $\varphi_{t_1,t_0}^X$ such that $\varphi_{t,0}^X=H_t$ for $t\in [0,1]$. By Lemma \ref{lem2vectorfieldpiece}
	\begin{align*}
		\left\{\Gamma_k:=\varphi_\frac{1}{k}^{X_\frac{k-1}{k}}\circ \dots \varphi_\frac{1}{k}^{X_\frac{1}{k}}\circ \varphi_\frac{1}{k}^{X_0}\right\}_{k\ge 1}	
	\end{align*}
	compactly converges to $\varphi_{1,0}^{X}=H$. Thus to prove $H$ can be compactly approximated by finite compositions of the automorphisms of types (\ref{for4specialaut11}) and (\ref{for4specialaut22}) we just need to prove $\varphi_t^{X_{t_0}}$ can be compactly approximated by finite compositions of the automorphisms of types (\ref{for4specialaut11}) and (\ref{for4specialaut22}) for any $t,t_0\in[0,1]$.
	
	Step 2. By $H_{t}\in \Autwcn_E$ we have $\omega=H_{t}^*\omega=\left(\varphi_{t,0}^X\right)^*\omega$ for $t\in [0,1]$, and hence
	\begin{align*}
		\left(\varphi_{t_1,t_0}^X\right)^*\omega=\left(\varphi_{t_1,0}^X\circ \varphi_{0,t_0}^X\right)^*\omega=\left(\left(\varphi_{t_0,0}^X\right)^{-1}\right)^* \left(\varphi_{t_1,0}^X\right)^*\omega=\omega
	\end{align*}
	for any $t_0,t_1$, thus by Lemma \ref{lem2covarianttensorfield}
	\begin{align*}
		\left(\mathrm{div}_\omega X_{t_0}\right)\omega=d(X_{t_0}\lrcorner \ \omega)=\mathcal{L}_{X_{t_0}}\omega=0
	\end{align*}
	for any $t_0$. Denote by $X_{t_0}=(V_1,\dots,V_n)$, then
	\begin{align*}
		\mathrm{div}_\omega X_{t_0}=z_1\dots z_n\sum_{j=1}^n\frac{\partial }{\partial z_j} \left(\frac{V_j}{z_1\dots z_n}\right)=0,
	\end{align*}
	By the definition of $X_t$ and $H_t|_E=\Id$ for any $t$ we have $X_t(z)=0$ for all $t$ and $z\in E$, thus $z_1\dots z_n|V_j$ for all $j$ and hence
	\begin{align}\label{for4homodiv2}
		z_1\dots z_n|(V_j)_m, \ \ \ \sum_{j=1}^n\frac{\partial }{\partial z_j} \left(\frac{(V_j)_m}{z_1\dots z_n}\right)=0
	\end{align}
	for any $j=1,\dots,n$ and $m\ge 1$ where $\left(X_{t_0}\right)_m:=\left((V_1)_m,\dots,(V_n)_m\right)$ is the $m$-homogeneous part of $X_{t_0}$. By Lemma \ref{lem2vectorfieldapprox} $\{\varphi_t^{\sum_{m=1}^k(X_{t_0})_m}\}_{k\ge 1}$ compactly converges to $\varphi_t^{X_{t_0}}$ for any $t_0,t$, thus we just need to prove $\varphi_t^{\sum_{m=1}^k(X_{t_0})_m}$ can be compactly approximated by finite compositions of the automorphisms of types (\ref{for4specialaut11}) and (\ref{for4specialaut22}) for any $k\ge 1$ and $t_0,t\in [0,1]$.
	
	Step 4. By (\ref{for4homodiv2}) and Proposition \ref{prop3liealgebras} we know $(X_{t_0})_1=\dots=(X_{t_0})_{n-1}=0$, and for every $m\ge n$, $(X_{t_0})_m$ can be written as a finite sum of the vector fields of the forms
	\begin{align}\label{for4vectorfield11}
		az^\alpha z_k\mathrm{e}_k
	\end{align}
	where $a\in \C, \ 1\le k\le n, \ \Vert\alpha\Vert_1=m-1, \ \alpha_1,\dots,\hat{\alpha_k}, \dots, \alpha_n>0, \ \alpha_k=0$, and
	\begin{align}\label{for4vectorfield22}
		a\alpha_n z^\alpha z_k\mathrm{e}_k- a\alpha_k z^\alpha z_n\mathrm{e}_n
	\end{align}
	where $a\in \C, \ 1\le k\le n-1, \ \alpha\in (\N^+)^n, \Vert\alpha\Vert_1=m-1$. But (\ref{for4vectorfield11}) is a complete vector field with time $t$ map
	\begin{align*}
		z\mapsto \left(z_1, \dots, z_{k-1}, z_ke^{atz^\alpha}, z_{k+1}, \dots , z_n \right),
	\end{align*}
	which is an automorphism of type (\ref{for4specialaut11}), and (\ref{for4vectorfield22}) is a complete vector field with time $t$ map
	\begin{align*}
		z\mapsto \left(z_1, \dots, z_{k-1}, z_ke^{a\alpha_n tz^\alpha}, z_{k+1}, \dots , z_{n-1},  z_ne^{-a\alpha_k tz^\alpha}\right),
	\end{align*}
	which is an automorphism of type (\ref{for4specialaut22}), thus by Lemma \ref{lem2vectorfieldsum} $\varphi_t^{\sum_{m=1}^k(X_{t_0})_m}$ can be compactly approximated by finite compositions of the automorphisms of types (\ref{for4specialaut11}) and (\ref{for4specialaut22}). This completes the whole proof.
\end{proof}

Finally we prove the last main theorem, this is more technical than the first two proofs, but the idea is similar.

\begin{proof}[\bf{Proof of Theorem \ref{mainthm3}}]
	
	Step 1. Let $G$ be the subgroup generated by the automorphisms of types (\ref{for1generalaut2}) and (\ref{for1rationalaut}). What we need to prove is that $G$ is meagre in $\Autwcsn$, this is the case if the subgroup
	\begin{align*}
		G_\mathrm{e}:=\{F\in G: F(\mathrm{e)}=\mathrm{e}\}
	\end{align*}
	is meagre in the subgroup $\Autwcsn_\mathrm{e}:=\{F\in \Autwcsn: F(\mathrm{e)}=\mathrm{e}\}$ where $\mathrm{e}:=(1,\dots,1)$ is the unity of the complex Lie group $(\Cs)^n$. This is because the map
	\begin{align*}
		\gamma: \Autwcsn&\to \Csn\times \Autwcsn_\mathrm{e}, \\
		F=(f_1,\dots,f_n)&\mapsto \left( F(\mathrm{e}), \left(\frac{f_1}{f_1(\mathrm{e})},\dots,\frac{f_n}{f_n(\mathrm{e})}\right)\right)
	\end{align*}
	is obviously a homeomorphism and $\gamma(G)=\Csn\times G_\mathrm{e}$, the last equality holds since for any $c\in \Csn$ the map $z\mapsto (c_1z_1,\dots,c_nz_n)$ is of type (\ref{for1generalaut2}) and hence in $G$. Thus $G$ is meagre in $\Autwcsn$ if and only if $\Csn\times G_\mathrm{e}$ is meagre in $\Csn\times \Autwcsn_\mathrm{e}$, this is the case if $G_\mathrm{e}$ is meagre in $\Autwcsn_\mathrm{e}$.
	
	Step 2. What we need to prove is $G_\mathrm{e}$ is meagre in $\Autwcsn_\mathrm{e}$, but $G_\mathrm{e}$ is generated by the automorphisms of type (\ref{for1generalaut2}) fixing $\mathrm{e}$ and (\ref{for1rationalaut}) (Note that (\ref{for1rationalaut}) fixes $\mathrm{e}$). To see this, note that (1) each $H$ of type (\ref{for1generalaut2}) (or (\ref{for1rationalaut})) can be written as $H=L_{H(\mathrm{e})}\circ \overline{H}$ where $L_c(z):=(c_1z_1,\dots,c_nz_n)$ for any $c\in \Csn$ and $\overline{H}:=L_{H(\mathrm{e})}^{-1}\circ H$ is of type (\ref{for1generalaut2}) (or (\ref{for1rationalaut})) fixing $\mathrm{e}$, (2) if $H$ is of type (\ref{for1generalaut2}) (or \ref{for1rationalaut})) and $c\in \Csn$ then $H\circ L_c=L_{c_1}\circ H_1$ for another $L_{c_1}$ and another $H_1$ which is also of type (\ref{for1generalaut2}) (or (\ref{for1rationalaut})) fixing $\mathrm{e}$. Thus if $F=F_1\circ \dots \circ F_k\in G_\mathrm{e}$ where each $F_j$ is of type (\ref{for1generalaut2}) or (\ref{for1rationalaut}), then we can push each $L_{F_j(\mathrm{e})}$ in $F=L_{F_1(\mathrm{e})}\circ \overline{F_1}\circ \dots \circ L_{F_k(\mathrm{e})}\circ \overline{F_k}$ to the far left hence we obtain $F=L_c\circ \overline{F_1}\circ \dots \circ \overline{F_k}$ for some $c\in \Csn$. This implies that $c=\mathrm{e}$ (or say $L_c=\Id$) since $F(\mathrm{e})=\overline{F_1}(\mathrm{e})=\dots=\overline{F_k}(\mathrm{e})=\mathrm{e}$ and hence $F=\overline{F_1}\circ \dots \circ \overline{F_k}\in G_\mathrm{e}$.
	
	Step 3. What we need to prove is $G_\mathrm{e}$ -- the subgroup generated by the automorphisms of type (\ref{for1generalaut2}) fixing $\mathrm{e}$ and (\ref{for1rationalaut}) -- is meagre in $\Autwcsn_\mathrm{e}$. We transfer this problem to $\C^n$. Let $\Pi(z)=(e^{2\pi iz_1},\dots,e^{2\pi iz_n})$ be the holomorphic universal covering map from $\C^n$ to $\Csn$, then $\Pi(0)=\mathrm{e}$. For every $F\in \Autwcsn_\mathrm{e}$ there is a unique $\tilde{F}\in \Autonecn$: $\tilde{F}(0)=0$, $\tilde{F}(z+\Z^n)=\tilde{F}(z)+\Z^n$ (as sets) for each $z\in \C^n$, satisfies following commutative diagram
	\begin{align*}
		\xymatrix{
			(\C^n,0)\ar[r]^{\tilde{F}} \ar[d]_{\Pi} & (\C^n,0)\ar[d]^{\Pi} \\
			(\Csn,\mathrm{e})\ar[r]_{F} & (\Csn,\mathrm{e}) \\
		}
	\end{align*}
	Conversely for every $\tilde{F}\in \Autonecn$ such that $\tilde{F}(0)=0$ and $\tilde{F}(z+\Z^n)=\tilde{F}(z)+\Z^n$ for each $z\in \C^n$, there is a unique $F\in \Autwcsn_\mathrm{e}$ satisfies above commutative diagram. This provides a topological group isomorphism
	\begin{align*}
		\Autonecn_{0,\Z^n}\to \Autwcsn_\mathrm{e}: \tilde{F}\mapsto F
	\end{align*}
	where
	\begin{multline*}
		\Autonecn_{0,\Z^n}:=\{\tilde{F}\in \Autonecn: \tilde{F}(0)=0,\ \tilde{F}(z+\Z^n)=\tilde{F}(z)+\Z^n\ \text{for each}\ z\}.
	\end{multline*}
	Under this isomorphism the automorphisms of types (\ref{for1generalaut2}) fixing $\mathrm{e}$ and (\ref{for1rationalaut}) correspond to the automorphisms in $\Autonecn_{0,\Z^n}$ of the forms
	\begin{align}\label{for4generalaut10}
		z\mapsto z+c\sum_{\alpha\in \Z^n}a_\alpha e^{2\pi i\alpha\cdot z}
	\end{align}
	where $c:=(c_1,\dots,c_n)\in \C^n$, $\sum a_\alpha z^\alpha\in \mathcal{O}((\C^*)^n)$ such that $\sum a_\alpha=0$, $a_\alpha =0$ if $c\cdot \alpha\neq 0$, and
	\begin{align}\label{for4SLnZ}
		z\mapsto \left(a_{11}z_1+\dots +a_{1n}z_n, \dots, a_{n1}z_1+\dots +a_{nn}z_n\right)
	\end{align}
	where $A:=(a_{ij})_{n\times n}\in \SL(n,\Z)$. Let $G_0$ be the subgroup generated by the automorphisms of types (\ref{for4generalaut10}) and (\ref{for4SLnZ}), what we need to prove is that $G_0$ is meagre in $\Autonecn_{0,\Z^n}$.
	
	Step 4. We decompose (\ref{for4generalaut10}) into a finite composition of the automorphisms of more special type. If $c=0$, then (\ref{for4generalaut10}) is the identity map, so we assume $c\neq 0$ now. Since $a_\alpha =0$ for any $\alpha$ such that $c\cdot \alpha\neq 0$, we have $\{\alpha\in \Z^n: a_\alpha\neq 0\}\subset \{\alpha\in \Z^n: c\cdot \alpha= 0\}$, the last one set is a subgroup of $\Z^n$ and by Theorem \ref{thm2freeabelian} it is a free abelian subgroup of rank $=k$, $k\le n-1$ since $c\neq 0$. Choose a basis $\{\beta_{1},\dots,\beta_{k}\}$ of this subgroup, we have
	\begin{align*}
		\sum_{\alpha\in \Z^n}a_\alpha e^{2\pi i\alpha\cdot z}=\sum_{\alpha\in \Z \beta_{1}+\dots+\Z \beta_{k}}a_\alpha e^{2\pi i\alpha\cdot z}.
	\end{align*}
	By $\Z=\N\cup \Z_{<0}$ we can divide $\sum_{\alpha\in \Z \beta_{1}+\dots+\Z \beta_{k}}$ into $2^k$ distinct parts, for example when $k=2$:
	\begin{align*}
		\begin{split}
			\sum_{\alpha\in \Z \beta_{1}+\Z \beta_{2}}a_\alpha e^{2\pi i\alpha\cdot z}&=\bigg(\sum_{\alpha\in \N \beta_{1}+\N \beta_{2}}+\sum_{\alpha\in \N \beta_{1}+\Z_{<0} \beta_{2}}+\\
			&\quad \quad \sum_{\alpha\in \Z_{<0} \beta_{1}+\N \beta_{2}}+\sum_{\alpha\in \Z_{<0} \beta_{1}+\Z_{<0} \beta_{2}}\bigg) a_\alpha e^{2\pi i\alpha\cdot z}\\
			&=a_0+\bigg(\sum_{x\in \N^2-\{0\}}+\sum_{x\in \N\times \Z_{<0}}+\\
			&\quad \quad \sum_{x\in \Z_{<0}\times \N}+\sum_{x\in (\Z_{<0})^2}\bigg) a_{x_1\beta_{1}+x_2\beta_{2}}e^{2\pi i(x_1\beta_{1}+x_2\beta_{2})\cdot z}\\
			&=a_0+\sum_{x\in \N^2-\{0\}}a_{x_1\beta_{1}+x_2\beta_{2}} (e^{2\pi i\beta_{1}\cdot z})^{x_1}(e^{2\pi i\beta_{2}\cdot z})^{x_2}\\
			&\ \ \ \ \ \ \ +\sum_{x\in \N\times \N^+}a_{x_1\beta_{1}-x_2\beta_{2}} (e^{2\pi i\beta_{1}\cdot z})^{x_1}(e^{-2\pi i\beta_{2}\cdot z})^{x_2}\\
			&\ \ \ \ \ \ \ +\sum_{x\in \N^+\times \N}a_{-x_1\beta_{1}+x_2\beta_{2}}(e^{-2\pi i\beta_{1}\cdot z})^{x_1}(e^{2\pi i\beta_{2}\cdot z})^{x_2}\\
			&\ \ \ \ \ \ \ +\sum_{x\in (\N^+)^2}a_{-x_1\beta_{1}-x_2\beta_{2}}(e^{-2\pi i\beta_{1}\cdot z})^{x_1}(e^{-2\pi i\beta_{2}\cdot z})^{x_2}, 
		\end{split}
	\end{align*}
	we can add some zero terms in the last three sums to make the sum indexes change to $\sum_{x\in \N^2-\{0\}}$, for example in the second sum $\sum_{x\in \N\times \N^+}$ we can add the terms
	\begin{align*}
		0\cdot  (e^{2\pi i\beta_{1}\cdot z})^{x_1}(e^{-2\pi i\beta_{2}\cdot z})^{0}, \ x_1=1,2,3,\dots, 
	\end{align*}
	and hence this sum changes to $\sum_{x\in \N^2-\{0\}}$, so as the last two sums, therefore we have 
	\begin{align*}
		\begin{split}
			\sum_{\alpha\in \Z \beta_{1}+\Z \beta_{2}}a_\alpha e^{2\pi i\alpha\cdot z}&=a_0+\sum_{x\in \N^2-\{0\}}\text{constant}\cdot (e^{2\pi i\beta_{1}\cdot z})^{x_1}(e^{2\pi i\beta_{2}\cdot z})^{x_2}\\
			&\ \ \ \ \ \ \ +\sum_{x\in \N^2-\{0\}}\text{constant}\cdot  (e^{2\pi i\beta_{1}\cdot z})^{x_1}(e^{-2\pi i\beta_{2}\cdot z})^{x_2}\\
			&\ \ \ \ \ \ \ +\sum_{x\in \N^2-\{0\}}\text{constant}\cdot (e^{-2\pi i\beta_{1}\cdot z})^{x_1}(e^{2\pi i\beta_{2}\cdot z})^{x_2}\\
			&\ \ \ \ \ \ \ +\sum_{x\in \N^2-\{0\}}\text{constant}\cdot (e^{-2\pi i\beta_{1}\cdot z})^{x_1}(e^{-2\pi i\beta_{2}\cdot z})^{x_2}. 
		\end{split}
	\end{align*}
	For general $k$ the derivation procedure is similar, thus we have
	\begin{align*}
		\begin{split}
			&\quad \sum_{\alpha\in \Z^n}a_\alpha e^{2\pi i\alpha\cdot z}\\
			&=a_0+\sum_{\substack{\gamma_j\in \{\beta_j,-\beta_j\}\\ \text{for}\ j=1,\dots,k}}\sum_{x\in \N^k-\{0\}} \text{constant}\cdot(e^{2\pi i\gamma_1\cdot z})^{x_1}\dots (e^{2\pi i\gamma_k\cdot z})^{x_k}\\
			&=a_0+\sum_{\substack{\gamma_j\in \{\beta_j,-\beta_j\}\\ \text{for}\ j=1,\dots,k}}\sum_{x\in \N^k-\{0\}} \bigg(\text{constant}\cdot \\
			&\quad\quad\quad\quad\quad\quad(e^{2\pi i\gamma_1\cdot z}-1+1)^{x_1}\dots (e^{2\pi i\gamma_k\cdot z}-1+1)^{x_k}\bigg)\\
			&=c_0+\sum_{\substack{\gamma_j\in \{\beta_j,-\beta_j\}\\ \text{for}\ j=1,\dots,k}}\sum_{x\in \N^k-\{0\}} c_{\gamma_1\dots\gamma_k,x}(e^{2\pi i\gamma_1\cdot z}-1)^{x_1}\dots (e^{2\pi i\gamma_k\cdot z}-1)^{x_k}
		\end{split}
	\end{align*}
	where $c_0,c_{\gamma_1\dots\gamma_k,x}$ are constants. Note that $\sum a_\alpha=0$, let $z=0$ we obtain $c_0=0$. Since every $c\cdot\beta_j=0$ we have that the map (\ref{for4generalaut10}) is the composition of the following $2^k$ automorphisms:
	\begin{multline*}
		z\mapsto z+c\sum_{x\in \N^k-\{0\}} c_{\gamma_1\dots\gamma_k,x}(e^{2\pi i\gamma_1\cdot z}-1)^{x_1}\dots (e^{2\pi i\gamma_k\cdot z}-1)^{x_k}, \ \gamma_j=\pm \beta_j\ \text{for}\ j=1,\dots,k
	\end{multline*}
	and these automorphisms are of type (\ref{for4generalaut10}) hence in $G_0$. Thus we in fact have shown that $G_0$ can be generated by the automorphisms of type (\ref{for4SLnZ}) and the automorphisms of the form
	\begin{align}\label{for4generalaut10s}
		z\mapsto z+c\sum_{\alpha\in \N^{k}-\{0\}} a_\alpha (e^{2\pi i\beta_1\cdot z}-1)^{\alpha_1}\dots (e^{2\pi i\beta_k\cdot z}-1)^{\alpha_k}
	\end{align}
	where $c:=(c_1,\dots,c_n)\in \C^n$, $1\le k \le n-1$, $\sum a_\alpha u^\alpha\in \mathcal{O}(\C^{k})$ and $\beta_{1},\dots,\beta_{k}\in \Z^n$ such that $c\cdot \beta_1=\dots =c\cdot \beta_{k}=0$.
	
	Step 5. Now we parameterize $G_0$. Note that there are only countably many nonempty subsets of $\Z^n $ consisting of no more than $n-1$ linear independent elements, denote these subsets by $\{\mathcal{A}_j:=\{\beta_{j1},\dots,\beta_{jk_j}\}\}_{j\ge 1}$, where $1\le k_j\le n-1$ for all $j$. For each $j\ge 1$ define the parameter space:
	\begin{multline*}
		\mathcal{P}_j:=V_j\times \bigg\{ \sum_{\alpha\in \N^{k_j}-\{0\}} a_\alpha \left( e^{2\pi i\beta_{j1}\cdot z}-1 \right)^{\alpha_1}\dots \left( e^{2\pi i\beta_{jk_j}\cdot z}-1 \right)^{\alpha_{k_j}}:  \sum a_\alpha w^\alpha \in \mathcal{O}(\C^{k_j}) \bigg\}.
	\end{multline*}
	where $V_j:=\{c\in \C^n: c\cdot\beta_{j1}=\dots=c\cdot \beta_{jk_j}=0\}$ is a complex linear space. If $(c,f)\in \mathcal{P}_j$ for some $j\ge 1$, denote $F^{c,f}(z)=z+cf$, then $F^{c,f}$ is of type (\ref{for4generalaut10s}). Conversely every automorphism of type (\ref{for4generalaut10s}) can be represented in this form. In addition we denote $\mathcal{P}_0=\SL(n,\Z)$ and $F^A$ as the map (\ref{for4SLnZ}) if $A\in \mathcal{P}_0$. Therefore if we define
	\begin{multline*}
		\Phi_j: \left(\mathcal{P}_0\times \dots \times \mathcal{P}_j\right)^j\to \Autonecn_{0,\Z^n}, \\
		\left(A_1,c_{11},f_{11},\dots,c_{1j},f_{1j},\dots,A_j,c_{j1},f_{j1},\dots,c_{jj},f_{jj}\right)\mapsto \\
		F^{c_{jj},f_{jj}}\circ \dots \circ F^{c_{j1},f_{j1}}\circ F^{A_j} \circ \dots \circ F^{c_{1j},f_{1j}}\circ \dots \circ F^{c_{11},f_{11}}\circ F^{A_1}
	\end{multline*}
	for each $j\ge 1$, then the union of the images $\cup_{j\ge 1}\mathrm{Im}(\Phi_j)=G_0$ (Note that the identity map $\Id$ can be produced in any $\mathcal{P}_j$). Hence to prove $G_0$ is meagre in $\Autonecn_{0,\Z^n}$ we just need to prove each $\mathrm{Im}(\Phi_j)$ is meagre in $\Autonecn_{0,\Z^n}$.
	
	Step 6. Fix a $j$, choose an appropriate $m\in \N^+$ and construct the following maps
	\begin{align*}
		\xymatrix{\left(\mathcal{M}_0\times \dots \times \mathcal{M}_j\right)^j \ar@<.5ex>[d]^(0.5)\iota \\ \ar@<.5ex>[u]^(0.5)\pi \left(\mathcal{P}_0\times \dots \times \mathcal{P}_j\right)^j  \ar@<.5ex>[r]^(.6){\Phi_j} & \Autonecn_{0,\Z^n}  \ar@<.5ex>[r]^(0.55){\Trm} & \Aonenm}
	\end{align*}
	such that
	\begin{itemize}
		\item [(i)]
		Each $\mathcal{M}_k$ is a subset of $\mathcal{P}_k$ and $\iota$ is the inclusion map, $\mathcal{M}_k$'s are also complex manifolds with $\dim \left(\mathcal{M}_0\times \dots \times \mathcal{M}_j\right)^j<\dim \Aonenm$.
		\item [(ii)]
		$\Trm\circ \Phi_j\circ \iota: \left(\mathcal{M}_0\times  \dots \times \mathcal{M}_j\right)^j\to \Aonenm$ is a smooth map.
		\item [(iii)]
		$\Trm\circ \Phi_j=\Trm\circ \Phi_j\circ \iota\circ \pi$.
	\end{itemize}
	We now proceed with the proof and leave the details of these maps to the end of this proof. By (i), (ii) and Lemma \ref{lem2smoothmeagre} $\mathrm{Im}(\Trm\circ \Phi_j\circ \iota)$ is meagre in $\Aonenm$, by (iii) $\mathrm{Im}(\Trm\circ \Phi_j)=\mathrm{Im}(\Trm\circ \Phi_j\circ \iota\circ \pi)=\mathrm{Im}(\Trm\circ \Phi_j\circ \iota)$ and hence $\mathrm{Im}(\Trm\circ \Phi_j)$ is meagre in $\Aonenm$, by Lemma \ref{lem2openkeepnonmeagre} and Proposition \ref{prop3rightinvAone} $\mathrm{Im}(\Phi_j)$ is meagre in $\Autonecn_{0,\Z^n}$, this proves what we want.
	
	Step 7. Finally we give the details in step 6. We choose a sufficiently large integer $m$ such that
	\begin{align*}
		nj^2+j^2\left( \begin{array}{c}
			m+n-1 \\
			n-1
		\end{array}\right)< n\left(\begin{array}{c}
			n+m \\
			n
		\end{array}\right)-n-	\left(\begin{array}{c}
			n+m-1 \\
			n
		\end{array}\right).
	\end{align*}
	This can be always done since the Left-hand side $=O(m^{n-1})$ but the Right-hand side $=O(m^n)$. Let $\mathcal{M}_0=\mathcal{P}_0$ and
	\begin{align*}
		\mathcal{M}_l:= \left\{(c,f)\in \mathcal{P}_l: a_\alpha=0\ \text{if}\ ||\alpha||_1>m\right\}
	\end{align*}
	for $l=1,\dots, j$, then $\mathcal{M}_l$ is a subset of $\mathcal{P}_l$ and also a complex manifold such that
	\begin{align*}
		\dim \mathcal{M}_l\le n+\left( \begin{array}{c}
			m+n-1 \\
			n-1
		\end{array}\right)
	\end{align*}
	for $l=1,\dots, j$ by Corollary \ref{coro2freesubgroup}, and hence
	\begin{align*}
		\dim \left(\mathcal{M}_0\times \dots \times \mathcal{M}_j\right)^j&\le nj^2+j^2\left( \begin{array}{c}
			m+n-1 \\
			n-1
		\end{array}\right)\\
		&<n\left(\begin{array}{c}
			n+m \\
			n
		\end{array}\right)-n-	\left(\begin{array}{c}
			n+m-1 \\
			n
		\end{array}\right)\\
		&=\dim \Aonenm
	\end{align*}
	by (\ref{for3dimAonenm}), thus (i) holds. By Corollary \ref{coro2coefficient} $\Trm\circ \Phi_j\circ \iota: \left(\mathcal{M}_0\times \dots \times \mathcal{M}_j\right)^j\to \Aonenm$ is a smooth map, thus (ii) holds. Finally we define $\pi$ as
	\begin{gather*}
		\pi (\xi):=\left(A_1,c_{11},g_{11},\dots,c_{1j},g_{1j},\dots,A_j,c_{j1},g_{j1},\dots,c_{jj},g_{jj}\right)
	\end{gather*}
	where
	\begin{gather*}
		\xi=\left(A_1,c_{11},f_{11},\dots,c_{1j},f_{1j},\dots,A_j,c_{j1},f_{j1},\dots,c_{jj},f_{jj}\right)\in \left(\mathcal{P}_0\times \dots \times \mathcal{P}_j\right)^j , \\
		f_{pq}=\sum_{\alpha\in \N^{k_q}-\{0\}} a_{pq\alpha} \left( e^{2\pi i\beta_{q1}\cdot z}-1 \right)^{\alpha_1}\dots \left( e^{2\pi i\beta_{qk_q}\cdot z}-1 \right)^{\alpha_{k_q}}, \\
		g_{pq}=\sum_{\substack{\alpha\in \N^{k_q}-\{0\} \\ \alpha_1+\dots+\alpha_{k_q}\le m}}  a_{pq\alpha} \left( e^{2\pi i\beta_{q1}\cdot z}-1 \right)^{\alpha_1}\dots \left( e^{2\pi i\beta_{qk_q}\cdot z}-1 \right)^{\alpha_{k_q}}
	\end{gather*}
	for $1\le p,q\le j$. Note that $F^{c_{pq},f_{pq}}$ and $F^{c_{pq},g_{pq}}$ have the same Taylor polynomials of order $m$ at 0, hence by Lemma \ref{lem3jetcalculate} we have
	\begin{align*}
		\Trm\circ\Phi_j(\xi)&=\Phi_j(\xi)_{\mo}\\
		&=\bigg(F^{c_{jj},f_{jj}}\circ \dots \circ F^{c_{j1},f_{j1}}\circ F^{A_j} \circ \dots \\
		&\quad\quad\quad\quad\quad\circ F^{c_{1j},f_{1j}}\circ \dots \circ F^{c_{11},f_{11}}\circ F^{A_1} \bigg)_{\mo} \\
		&=\bigg(F^{c_{jj},g_{jj}}\circ \dots \circ F^{c_{j1},g_{j1}}\circ F^{A_j} \circ \dots \\
		&\quad\quad\quad\quad\quad\circ F^{c_{1j},g_{1j}}\circ \dots \circ F^{c_{11},g_{11}}\circ F^{A_1} \bigg)_{\mo} \\
		&=\Phi_j(\iota \circ \pi(\xi))_{\mo}=\Trm \circ \Phi_j\circ \iota\circ \pi(\xi)
	\end{align*}
	for any $\xi\in \left(\mathcal{P}_0\times \dots \times \mathcal{P}_j\right)^j$ as above, thus (iii) holds. This completes the whole proof.
\end{proof}

\bibliographystyle{amsalpha}
\bibliography{ref}

\end{document}